\documentclass[11pt,leqno]{article}

\usepackage{amsfonts,latexsym,amsmath,amssymb,amsthm}
\usepackage{fullpage}
\usepackage{hyperref}
\usepackage{setspace}
\usepackage{dsfont}

\newtheorem{theorem}{Theorem}[section]
\newtheorem{lemma}[theorem]{Lemma}
\newtheorem{proposition}[theorem]{Proposition}
\newtheorem{corollary}[theorem]{Corollary}

\newtheorem{remark}[theorem]{Remark}
\theoremstyle{definition}

\newtheorem{example}[theorem]{Example}

\theoremstyle{remark}

\numberwithin{equation}{section}

\newcommand{\ls}{\leqslant}
\newcommand{\gr}{\geqslant}

\renewcommand{\geq}{\geqslant}

\hypersetup{colorlinks=true,linkcolor=blue,citecolor=blue,urlcolor=blue}

\begin{document}
\small

\title{\bf Random polytopes under wet-part doubling}
\author{Minas Pafis}
\date{}
\maketitle

\begin{abstract}\footnotesize
We study random polytopes generated by $N$ independent points distributed according to a probability measure $\mu$ on $\mathbb{R}^n$. 
Our main tools are the Tukey half-space depth $q_\mu$ and the wet-part function $w_\mu(t)=\mu(\{x:q_\mu(x) \ls t\})$. We characterize 
wet-part doubling by $1/N$ depth scale comparisons for the expected missing measure and the expected number of vertices, and derive 
moment and tail estimates. Using the half-space depth we also obtain sharp bounds for the expected number of higher-dimensional faces. 
We specialize these results to log-concave measures on $\mathbb{R}^n$. In particular, we prove that $\mathbb{E} f_k(P_N)\approx_n Nw_\mu(1/N)$ 
for every face dimension $0\ls k\ls n-1$ and every log-concave probability measure $\mu$ on $\mathbb{R}^n$.
\end{abstract}

\section{Introduction}\label{sec:introduction}

Let $K$ be a convex body in $\mathbb R^n$, let $\mu_K$ be the normalized
Lebesgue measure on $K$, and $X_1,\ldots,X_N$ be independent random points with distribution $\mu_K$. The random polytope $P_N=\operatorname{conv}\{X_1,\ldots,X_N\}$ approximates $K$. Some basic parameters related to $P_N$ are the missing proportion 
$\mu_K(K\setminus P_N)$ and the number $f_k(P_N)$ of its $k$-dimensional faces.
The study of random polytopes began with R\'enyi and Sulanke \cite{Renyi-Sulanke-1963,Renyi-Sulanke-1964}, who computed 
the asymptotic behavior of the expectations of these parameters for random polygons. Efron
\cite{Efron-1965} then identified the exact relationship between the number of vertices and missing volume,
\begin{equation}\label{eq:intro-classical-efron}
\mathbb E f_0(P_N)=N\,\mathbb E\mu_K(K\setminus P_{N-1}),\quad N\gr2.
\end{equation}
This identity remains valid for every probability measure $\mu$ with no atoms, when missing volume is replaced by missing probability measure.

The geometric quantity that unifies these questions is the wet part. Let $q_K$ denote the half-space depth for $\mu_K$, 
defined by
$$q_K(x)=\inf\{\mu_K(K\cap H): H\text{ is a closed half-space containing }x\}$$ 
for every $x\in K$, and set 
$$U_K(t)=\{x\in K:q_K(x)\ls t\},\quad w_K(t)=\mu_K(U_K(t))$$
for $t>0$. Its complement is the interior of the corresponding convex floating body at level $t$. The economic cap-covering theorem of B\'ar\'any and Larman
\cite[Theorem~6]{Barany-Larman-1988}, drawing on Macbeath's centrally symmetric regions \cite{Macbeath-1952} and the earlier
covering method of Ewald, Larman and Rogers \cite{Ewald-Larman-Rogers-1970}, organizes $U_K(t)$ into a
controlled number of caps, each of relative volume $O_n(t)$, with disjoint subsets of comparable volume. Their random polytope theorem
\cite[Theorem~1]{Barany-Larman-1988} then gives
\begin{equation}\label{eq:intro-classical-wet-missing}
\mathbb E\mu_K(K\setminus P_N)\approx_n w_K(1/N), \quad \mathbb E f_0(P_N)\approx_n Nw_K(1/N).
\end{equation}
for $N$ sufficiently large depending only on $n$. The same authors established a dimensional power comparison between $w_K(\lambda t)$ and $w_K(t)$
\cite[Theorem~7]{Barany-Larman-1988}.

The estimates depend on the shape of $K$. For a fixed polytope in dimension $n\geq 2$, the wet part has order $t(\log(1/t))^{n-1}$ as $t\to 0^+$. For a convex body with sufficiently smooth boundary and everywhere positive Gaussian curvature, the wet part has order $t^{2/(n+1)}$. The expected number of vertices has order $(\log N)^{n-1}$ in the polytope case and $N^{(n-1)/(n+1)}$ in the smooth case. The constants may depend on $K$.

For smooth convex bodies, the relation between these estimates and affine surface area was studied by Sch\"utt and Werner \cite{Schutt-Werner-1990} and B\'ar\'any \cite{Barany-1992}. Results on face numbers and random polytopes were proved by Buchta \cite{Buchta-1984}, B\'ar\'any \cite{Barany-1989}, B\'ar\'any and Buchta \cite{Barany-Buchta-1993}, and B\'ar\'any and F\"uredi \cite{Barany-Furedi-1988}. Face numbers in all dimensions and their asymptotic behavior of their expectation were studied by Reitzner \cite{Reitzner-2005}; see also~\cite{Reitzner-Survey-2010}. Bounds for deviations and concentration were proved by Vu \cite{Vu-2005} and Brunel \cite{Brunel-2020}. Exact formulas for some classes of rotationally invariant probability measures were obtained in \cite{Kabluchko-Thale-Zaporozhets-2020}.

\medskip

Let $\mu$ be a Borel probability measure on $\mathbb R^n$. Define
$$
q_\mu(x)=\inf\{\mu(H):H\text{ is a closed half-space containing }x\},\quad
W_\mu(t)=\{q_\mu\ls t\},\quad
w_\mu(t)=\mu(W_\mu(t)).
$$
Let $P_N$ be the convex hull of $N$ independent random points with distribution $\mu$, and set $M_N=1-\mu(P_N)$. We study estimates for $\mathbb{E} M_N$ in terms of $w_\mu$.

B\'ar\'any, Fradelizi, Goaoc, Hubard and Rote \cite[Theorem~2]{Barany-Et-Al-2020} proved that
\begin{equation}\label{eq:general-lower-bound}
\frac{1}{4}w_\mu(1/N)\ls\mathbb{E} M_N
\end{equation}
for every probability measure $\mu$. Their upper bound involves the value of $w_{\mu}$ at the larger depth $\log N/N$. They also gave an example 
showing that this logarithmic factor cannot be removed for general probability measures. Here we consider measures whose wet parts satisfy the doubling condition
$$w_\mu(2t)\ls D w_\mu(t).$$
Under this condition, we obtain an upper bound of order $w_\mu(1/N)$. 

The class of log-concave probability measures includes uniform probability measures on convex bodies. Brazitikos, Giannopoulos and the author \cite{Brazitikos-Giannopoulos-Pafis-Depth-2024, Brazitikos-Giannopoulos-Pafis-Threshold-2024} studied half-space depth and thresholds for the expected measure of random polytopes generated by log-concave distributions. In this paper, we prove estimates in terms of $w_\mu$. We first consider measures whose wet parts satisfy a doubling condition. We then prove estimates that hold uniformly for log-concave probability measures.

This is the third paper in a series. In the first paper \cite[Theorem~1.1]{Giannopoulos-Pafis-wet}, it is proved that, for $n\gr2$,
\begin{equation}\label{eq:intro-companion-nearlinear}
w_\mu(\lambda t)\ls C^n\lambda\left(1+\frac{\log\lambda}{n-1}\right)^{n-1}w_\mu(t),\quad \lambda>1,\quad 0<t<1/\lambda.
\end{equation}
In particular, for every $\varepsilon>0$, there exists a constant $C_{n,\varepsilon}>0$ such that
$$w_\mu(\lambda t)\ls C_{n,\varepsilon}\lambda^{1+\varepsilon}w_\mu(t)$$
under the same conditions. The examples in \cite[Theorem~1.2]{Giannopoulos-Pafis-wet} show that the factor $\lambda^{1+\varepsilon}$ cannot in general be replaced by $\lambda$ with a constant independent of $\lambda$. For $n=1$, the exact formula is $w_\mu(t)=2t$ for $0<t\ls1/2$.

In the second paper \cite{Pafis-caps}, we proved several geometric estimates. These include the economic half-space covering \cite[Theorem~3.1]{Pafis-caps}, the containment of entire small half-spaces \cite[Corollary~4.7]{Pafis-caps}, and absolute and relative estimates for wet parts with exponent $\alpha_n=2/(n+1)$ \cite[Theorem~5.3, Theorem~1.5]{Pafis-caps}. The relative estimate gives bounds for wet parts at smaller depths, while \eqref{eq:intro-companion-nearlinear} gives bounds for wet parts at larger depths. Below, we explain how these estimates are used to prove the probabilistic results of this paper.

\medskip\noindent\textbf{Main results and organization.}
We first show that for non-atomic measures, wet-part doubling is exactly the assumption needed to obtain an upper bound for $\mathbb{E} M_N$ at the same depth level $1/N$ as in \eqref{eq:general-lower-bound}.

\begin{theorem}\label{th:intro-characterization}
Assume that $\mu$ has no atoms. The following conditions are equivalent:
\begin{enumerate}
\item[\rm (i)] $w_\mu(2t)\ls D w_\mu(t)$ for all sufficiently small $t>0$.
\item[\rm (ii)] $\mathbb{E} M_N\ls Cw_\mu(1/N)$ for all sufficiently large $N$.
\item[\rm (iii)] $\mathbb{E} f_0(P_N)\ls CNw_\mu(1/N)$ for all sufficiently large $N$.
\end{enumerate}
If these conditions hold, then
$\mathbb{E}M_N\approx w_\mu(1/N)$ and $\mathbb{E}f_0(P_N)\approx Nw_\mu(1/N)$.
\end{theorem}

The proof of Theorem~\ref{th:intro-characterization} uses Efron's identity \eqref{eq:prelim-efron}, the Laplace transform of $q_\mu$, and the point containment result of \cite[Theorem~14]{Hayakawa-Lyons-Oberhauser-2023}. In Section~\ref{sec:wet-regularity} we provide the proof and establish 
moment and tail bounds for $M_N$. In Section~\ref{sec:vertices} we use a localized form of Efron's identity to study the way the vertices are 
distributed among the level sets of $q_\mu$. We also give moment and tail bounds for $f_0(P_N)$.

In Section~\ref{sec:faces} we consider faces of higher dimensions. For a general hyperplane-null distribution that satisfies the doubling
condition, the expected face numbers are not necessarily of order $Nw_\mu(1/N)$. For every $0\ls k\ls n-1$, we obtain the bounds
\begin{equation}\label{eq:intro-general-faces}
c_{k}Nw_\mu(1/N)\ls\mathbb E f_k(P_N)\ls C_{n,k,D}[Nw_\mu(1/N)]^{r_{n,k}},\quad r_{n,k}=\min\{k+1,\lfloor n/2\rfloor\}.
\end{equation}
The moment-curve example in Proposition~\ref{prop:moment-curve-faces} shows that the exponent in the upper bound is optimal in general. We also give a sufficient condition for a linear upper bound. Let $T_\mu$ be the measure of the smaller half-space bounded by the hyperplane through $n$ independent sample points. Assume that
\begin{equation}\label{eq:intro-hyperplane}
\mathbb{P}(T_\mu\ls t)\ls C_n t^{n-1}w_\mu(t)
\end{equation}
for all sufficiently small $t$. Under this assumption, the exact facet formula in Theorem~\ref{th:facet-criterion} gives a linear upper bound for the expected number of facets. Standard inequalities for face numbers give the same type of bound for faces of all dimensions.

In Section~\ref{sec:logconcave}, we apply these results to log-concave distributions, using the geometric estimates from \cite{Giannopoulos-Pafis-wet,Pafis-caps}.

\begin{theorem}\label{th:intro-logconcave}
Let $n\gr1$ and $\alpha_n=2/(n+1)$. There exist constants $c,C_n>0$ such that, for every log-concave probability measure $\mu$ on $\mathbb{R}^n$ and every $N\gr 2$,
$$cw_\mu(1/N)\ls \mathbb{E}M_N\ls C_nw_\mu(1/N),\quad cNw_\mu(1/N)\ls \mathbb{E}f_0(P_N)\ls C_nNw_\mu(1/N).$$
For every $p\gr1$,
$$\|M_N\|_{L^p}\ls C_nw_\mu(p/N)\ls C_n(p/N)^{\alpha_n}, \quad \|f_0(P_N)\|_{L^p}\ls C_nNw_\mu(p/N) \ls C_nN(p/N)^{\alpha_n}.$$
The exponent $\alpha_n$ is optimal uniformly over the class of log-concave probability measures.
\end{theorem}

We then consider whether the expected numbers of faces of all dimensions are comparable to $Nw_\mu(1/N)$, with constants independent of the log-concave distribution. The following theorem gives a positive answer.

\begin{theorem}\label{th:intro-all-faces}
For every $n\gr2$ and $0\ls k\ls n-1$, there exist constants $c_{k},C_{n,k}>0$ and an integer $N_n$ such that, for every log-concave probability measure $\mu$ on $\mathbb{R}^n$,
\begin{equation}\label{eq:intro-all-faces}
c_{k}Nw_\mu(1/N)\ls \mathbb{E}f_k(P_N)\ls C_{n,k}Nw_\mu(1/N),\quad N\gr N_n.
\end{equation}
\end{theorem}

Section~\ref{sec:preliminaries} contains the notation, definitions, and auxiliary results used in the proofs.

\section{Preliminaries}\label{sec:preliminaries}

\noindent\textbf{\S~2.1. Notation and assumptions.}
We work in ${\mathbb R}^n$, which is equipped with the standard inner product  $\langle\cdot ,\cdot\rangle $. We denote the corresponding Euclidean norm by $|\cdot |$. We write $S^{n-1}$ for the unit sphere, while $\sigma$ denotes the surface area measure on $S^{n-1}$.

Let $\mu$ be a Borel probability measure on $\mathbb R^n$, $n\gr1$. If $T:\mathbb{R}^n \to \mathbb{R}^k$ is a Borel measurable function, we denote by $T_{\#}\mu$ the push-forward of $\mu$ under $T$.

A probability measure $\mu$ on $\mathbb{R}^n$ has no atoms if $\mu(\{x\})=0$ for every $x\in\mathbb R^n$.
We call $\mu$ hyperplane-null if it assigns measure zero to every hyperplane.
We say that $\mu$ is full-dimensional if $\mu(H)<1$ for every hyperplane $H$ in $\mathbb{R}^n$. Hyperplane-null measures have no atoms and are full-dimensional.

A Borel probability measure $\mu$ on $\mathbb{R}^n$ is log-concave if it is full-dimensional and satisfies $\mu((1-s)A+sB)\gr \mu(A)^{1-s}\mu(B)^s$ for all compact sets $A,B$ and every $s\in(0,1)$. A log-concave probability measure has a density and thus is hyperplane-null.

Let $X_1,X_2,\ldots$ be independent random points with distribution $\mu$ on $\mathbb{R}^n$.
The random points are exchangeable.
For $N\gr1$ let
\begin{equation}\label{eq:prelim-sample}
P_N=\operatorname{conv}\{X_1,\ldots,X_N\},\quad M_N=1-\mu(P_N),\quad V_N=f_0(P_N).
\end{equation}
Here $f_k(P)$ denotes the number of $k$-dimensional faces of a polytope $P$, so $f_0(P)$ is the number of its vertices. $\mathbb E$ and $\mathbb{P}$ refer to the sampling distribution. If $\mu$ is hyperplane-null then the affine hull of $X_1\ldots,X_n$ is a hyperplane $H_X$ almost surely. Write
$H_X^+,H_X^-$ for its two closed sides and define 
\begin{equation}\label{eq:Gmu}G_\mu(t)=\mathbb{P}\bigl(\min\{\mu(H_X^+),\mu(H_X^-)\}\ls t\bigr).\end{equation}

The half-space depth and the wet-part function are
\begin{equation}\label{eq:prelim-depth}
q_\mu(x)=\inf\{\mu(H):H\text{ is a closed half-space containing }x\}\quad\text{and}\quad  w_\mu(t)=\mu(\{x:q_\mu(x)\ls t\}).
\end{equation}
Observe that $w_\mu(t)=1$ for every $t \gr 1$. We write $W_\mu(t)=\{x:q_\mu(x)\ls t\}$ for the wet part of $\mu$ at level $t$. We say that $w_\mu$ is doubling if there exists a constant $D>0$ such that
\begin{equation}\label{eq:doubling}
w_\mu(2t)\ls D w_\mu(t),\quad 0<t<1/2.
\end{equation}
We use $A_N\lesssim B_N$ to mean $A_N\ls CB_N$ for some absolute constant $C>0$, and $A_N\approx B_N$ when both
comparisons hold. We also write $A_N\approx_\xi B_N$ if the implicit constants depend additionally on $\xi$. 

For $n\gr2$ and $0\ls k\ls n-1$, write
\begin{equation}\label{eq:prelim-rmk}
r_{n,k}=\min\{k+1,\lfloor n/2\rfloor\},\quad \kappa_n=\frac{\log2}{4n}.
\end{equation}

For $N \gr 1$ we define the normalized expected vertex intensity by
\begin{equation}\label{eq:prelim-vertex-intensity}
\Pi_{\mu,N}(A)=\frac{1}{\mathbb EV_N}\, \mathbb E\sum_{v\in\operatorname{vert}(P_N)} \mathbf1_{\{Nq_\mu(v)\in A\}},
\end{equation}
for every Borel subset $A$ of $[0,\infty)$, where $\operatorname{vert}(P_N)$ is the set of vertices of $P_N$.

\medskip 

\noindent\textbf{\S~2.3. Point containment and vertex counting.}
We shall use the following theorem of Hayakawa, Lyons and Oberhauser
\cite[Theorem~14]{Hayakawa-Lyons-Oberhauser-2023}.

\begin{theorem}\label{th:prelim-point-capture}
Let $\mu$ be any probability measure on $\mathbb R^n$ and let
$x\in\mathbb R^n$ with $q_\mu(x)>0$. If
$b\gr 3n/q_\mu(x)$ is an integer, then
\begin{equation}\label{eq:prelim-point-capture}
 \mathbb{P}\big(x\in\operatorname{conv}\{X_1,\ldots,X_b\}\big)\gr\frac12.
\end{equation}
\end{theorem}

The weaker bound \eqref{eq:prelim-point-capture} suffices for
Lemma~\ref{lem:noncapture}. The other classical identity we use
is due to Efron \cite{Efron-1965}. For a measure with no atoms,
\begin{equation}\label{eq:prelim-efron}
 \mathbb E V_N=N\mathbb E M_{N-1},\quad N\gr2.
\end{equation}
The localized form of this identity is proved in
Theorem~\ref{th:localized-vertices}.

\medskip

\noindent\textbf{\S~2.4. Classical face-number inequalities.}
For $n\gr2$, let $C(v,n)$ denote a cyclic $n$-polytope with $v$ vertices.
We use McMullen's Upper Bound Theorem \cite{McMullen-1970}; see also \cite{Ziegler-1995}. For every $n$-polytope $P$ with $v$ vertices and every $0\ls k\ls n-1$, we have
\begin{equation}\label{eq:prelim-ubt}
 f_k(P)\ls f_k(C(v,n))\ls C_{n,k}v^{r_{n,k}}.
\end{equation}
Moreover, if $P$ is simplicial, then
\begin{equation}\label{eq:prelim-lbt}
 f_k(P)\gr \frac{v}{k+1}.
\end{equation}
Indeed, every vertex belongs to at least one $k$-face, and each
$k$-face has exactly $k+1$ vertices when $P$ is simplicial.

\medskip

\noindent\textbf{\S~2.5. Results on wet parts.} We collect the results from \cite{Giannopoulos-Pafis-wet,Pafis-caps} concerning the wet part of log-concave probability measures that will be needed in Section~\ref{sec:logconcave}.

The near-linear upper growth estimate is \cite[Theorem~1.1]{Giannopoulos-Pafis-wet}.
\begin{theorem}
\label{th:prelim-wet-doubling}
There exists an absolute constant $C\gr1$ such that for every $n\gr2$,
every log-concave probability measure $\mu$ on
$\mathbb R^n$, and $\lambda>1$, $0<t<1/\lambda$,
\begin{equation}\label{eq:prelim-near-linear-bound}
 w_\mu(\lambda t)\ls C^n\lambda
 \left(1+\frac{\log\lambda}{n-1}\right)^{n-1}w_\mu(t).
\end{equation}
For $n=1$, one has $w_\mu(t)=\min\{2t,1\}$.
\end{theorem}

We shall use the following consequence. For every $\varepsilon \in (0,1)$
\begin{equation}\label{eq:prelim-wet-doubling-bound}
 w_\mu(\lambda t)\ls A_\varepsilon^n\lambda^{1+\varepsilon}w_\mu(t),
 \quad\lambda>1,\quad0<t<1/\lambda,
\end{equation}
where $A_\varepsilon$ is a constant depending only on $\varepsilon$.

We will also need an upper bound for $w_\mu(t)$ \cite[Theorem~5.3]{Pafis-caps}, as well as a reverse comparison of wet parts at different level sets \cite[Theorem~1.5]{Pafis-caps}.

\begin{theorem}\label{th:prelim-caps-bounds}
Let $n\gr1$ and set $\alpha_n=2/(n+1)$. There exist constants $A_n,D_n,t_n>0$ such that, for every log-concave probability measure $\mu$ on $\mathbb R^n$,
\begin{align}
w_\mu(t)&\ls A_n t^{\alpha_n} \qquad \qquad \quad(t>0),
\label{eq:prelim-wet-absolute}\\
w_\mu(s)&\ls D_n(s/t)^{\alpha_n}w_\mu(t)
\quad(0<s\ls t<t_n).
\label{eq:prelim-wet-relative}
\end{align}
The exponent $\alpha_n$ is optimal.
\end{theorem}

The next theorem gives an upper bound for the function $G_\mu$, which was defined by \eqref{eq:Gmu}, in terms of $w_\mu$; see \cite[Corollary~4.8]{Pafis-caps}.

\begin{theorem}\label{th:logconcave-random-hyperplanes}
For every $n\gr2$, there exists a constant $C_n>0$ such that every log-concave probability measure $\mu$ on $\mathbb{R}^n$ satisfies
\begin{equation}\label{eq:general-logconcave-hyperplanes}
G_\mu(t)\ls C_n t^{n-1}w_\mu(t),
\quad 0<t<\sup_x q_\mu(x).
\end{equation}
\end{theorem}

\section{Depth and missing measure}\label{sec:wet-regularity}

In this section, we prove that the expected missing measure is of order $w_\mu(1/N)$ if and only if the wet part satisfies a doubling condition. By Efron's identity, this condition also implies that the expected number of vertices is of order $Nw_\mu(1/N)$. The proof uses Laplace transforms of the distribution of $q_\mu$. We also prove moment bounds and upper and lower tail bounds for $M_N$.

\medskip\noindent\textbf{\S~3.1. Wet part doubling.} For $s\gr0$ and every integer $p\gr1$ define
\begin{equation}\label{eq:Phi-def}
\Phi_\mu(s)=\int e^{-sq_\mu(x)}\,d\mu(x)\quad\text{and}\quad 
\Phi_{\mu,p}(s)=\left(\int_{[0,1]}e^{-st}\,d(w_\mu(t)^p)\right)^{1/p}.
\end{equation}
The constant $ \kappa_n=\frac{\log2}{4n}$ is defined in \eqref{eq:prelim-rmk}.

For $D>1$, the condition that $w_\mu$ is $D$-doubling means that $w_\mu(2t)\ls D w_\mu(t)$ for every $0<t<1/2$. When $D$ is fixed, we set
$\beta=\log_2D$. When the sample size $N$ is fixed, we write
$$w_N=w_\mu(1/N).$$
The following elementary bound requires only that $\mu$ has no atoms.

\begin{lemma}\label{lem:depth-range}
Assume that $\mu$ has no atoms. Then $q_\mu(x)\ls 1/2$ for every $x\in\mathbb{R}^n$,  and hence $w_\mu(t)=1$ for every $t\gr 1/2$.
Moreover,\begin{equation}\label{eq:w-lower}
 w_\mu(t)\gr t, \quad 0<t\ls1.
\end{equation}
\end{lemma}

\begin{proof}
Fix $x$. If $n\gr2$ then for any $z\neq x$ the set of directions $u\in S^{n-1}$ satisfying $\langle u,z-x\rangle=0$
has $\sigma$-measure zero. For $u \in S^{n-1}$ we consider the hyperplane $H_u(x)=\{z: \langle z,u\rangle= \langle x,u\rangle\}$ that passes through $x$ and is perpendicular to $u$. Fubini's theorem gives $$\int_{S^{n-1} }\mu(H_u(x)) \, d\sigma(u)=\mu(\{x\})=0,$$ since $\mu$ has no atoms. Therefore, $\mu(H_u(x))=0$ for almost every $u \in S^{n-1}$. The two closed half-spaces bounded by such a hyperplane have $\mu$-measures adding to one, and hence at least one has 
$\mu$-measure at most $1/2$. For $n=1$ we use the point $\{x\}$ as the separating hyperplane.

Now let $X,Y$ be independent random vectors with distribution $\mu$. Since $\mu$ has no atoms, we have
$\mathbb{P}(X=Y)=0$. Again Fubini's theorem gives $$\int_{S^{n-1}} \mathbb{P} \big(\langle X,u \rangle=\langle  Y,u\rangle \big)=\mathbb{P}(X=Y)=0,$$ which implies that almost every one-dimensional projection $\langle u,X\rangle$
has no atoms. If we fix such a direction then, for $0<t\ls1/2$, the lower and upper quantile half-spaces of probability
$t$ are disjoint up to null sets, and every point $x$ in either half-space satisfies $q_{\mu}(x)\ls t$. Since their union has $\mu$-measure $2t$, we have proved \eqref{eq:w-lower}.
For $t\gr1/2$ we use the first assertion.
\end{proof}

Lemma~\ref{lem:polynomial-scale} extends \eqref{eq:doubling}
to arbitrary scales.

\begin{lemma}\label{lem:polynomial-scale}Assume that $\mu$ has no atoms and $w_\mu$ is $D$-doubling. If we set $\beta=\log_2D$, then
\begin{equation}\label{eq:wet-power-lower}
w_\mu(t)\gr t^\beta ,\quad 0<t<1/2.
\end{equation}
Moreover, for every $\lambda\gr1$ and $t>0$,
\begin{equation}\label{eq:polynomial-scale}
w_\mu(\lambda t)\ls D\lambda^\beta w_\mu(t).
\end{equation}
\end{lemma}

\begin{proof}
Fix $0<t<1/2$ and let $k=\left\lceil\log_2\frac1{2t}\right\rceil$. Then $2^kt\in[1/2,1)$, so Lemma~\ref{lem:depth-range} and $k$ iterations of \eqref{eq:doubling} give
$$1=w_\mu(2^kt)\ls D^k w_\mu(t).$$
Since $k<\log_2(1/t)$ and $D=2^\beta$, we get
$$D^k<t^{-\beta},$$
which proves \eqref{eq:wet-power-lower}.

Now, let $\lambda\gr1$. If $t\gr1/2$, then \eqref{eq:polynomial-scale} is immediate. So, we may assume that $t<1/2$. If $\lambda t<1/2$, we set $k=\lceil\log_2\lambda\rceil$. Iterating \eqref{eq:doubling} we get
$$w_\mu(\lambda t)\ls w_\mu(2^kt)\ls D^k w_\mu(t)\ls D\lambda^\beta w_\mu(t).$$
If $\lambda t\gr1/2$, then $w_\mu(\lambda t)=1$, while \eqref{eq:wet-power-lower} gives
$$D\lambda^\beta w_\mu(t)\gr D(\lambda t)^\beta\gr D2^{-\beta}=1.$$
This proves \eqref{eq:polynomial-scale}.
\end{proof}

Lemma~\ref{lem:Phi-doubling} compares $\Phi_\mu$ with
$w_\mu$ at reciprocal scales.

\begin{lemma}\label{lem:Phi-doubling}
Assume that $\mu$ has no atoms and $w_\mu$ is $D$-doubling. For every fixed $a>0$ there exists a constant $C_{a,D}>0$ such that, 
for every $N\gr1$,
\begin{equation}\label{eq:Phi-doubling}
e^{-a}w_\mu(1/N) \ls \Phi_\mu(aN) \ls C_{a,D}w_\mu(1/N).
\end{equation}
\end{lemma}

\begin{proof}On the set $\{q_\mu\ls1/N\}$ the integrand in \eqref{eq:Phi-def} is at least $e^{-a}$, and this gives the lower bound. 
For the upper bound, we decompose into the sets $\{q_\mu\ls1/N\}$ and $\{2^j/N<q_\mu\ls2^{j+1}/N\}$, $j\gr0$. 
From Lemma~\ref{lem:polynomial-scale} we get
$$\Phi_\mu(aN) \ls w_\mu(1/N)+\sum_{j=0}^\infty e^{-a2^j}w_\mu(2^{j+1}/N)\ls\left(1+D\sum_{j=0}^\infty e^{-a2^j}2^{\beta(j+1)}\right)w_\mu(1/N).$$
Finally, we note that the sum of the last series is finite and depends only on $a$ and $D$.
\end{proof}

\medskip 

\noindent\textbf{\S~3.2. Point containment.} We shall estimate the probability that a fixed point is outside the sample polytope. 
For every $x\in\mathbb{R}^n$ we define
$$r_N(x)=\mathbb{P}(x\notin P_N).$$
As a result, we obtain estimates for point containment when $q_\mu(x)\ls t$.

\begin{lemma}\label{lem:noncapture}For every probability measure $\mu$ on $\mathbb{R}^n$, every $N\gr1$, and every $x\in\mathbb{R}^n$,
\begin{equation}\label{eq:pointwise-two-sided}
(1-q_\mu(x))^N\ls r_N(x)\ls2e^{-\kappa_nNq_\mu(x)}.
\end{equation}
Consequently, if $x \in W_\mu(t)$ then \begin{equation}\label{eq:shallow-capture}
\mathbb{P}(x\in P_N)\ls Nt.
\end{equation}
\end{lemma}

\begin{proof}For the lower bound we may assume that $q_\mu(x)<1$, otherwise there is nothing to prove. We fix $0<\varepsilon<1-q_\mu(x)$ 
and choose a closed half-space
$$H=\{z:\langle u,z \rangle\gr a\}$$
containing $x$, with $\mu(H)\ls q_\mu(x)+\varepsilon$. If no sample point lies in $H$, then $\langle u, X_i\rangle<a$ for every $i$. Hence every point $y$ of $P_N$ also satisfies $\langle u,y\rangle <a$, while $x\in H$. Thus $x\notin P_N$, and
$$r_N(x)\gr(1-q_\mu(x)-\varepsilon)^N.$$
Then, we let $\varepsilon\to 0$.

For the upper bound, if $q_\mu(x)=0$ there is nothing to prove. Therefore, we assume $q_\mu(x)>0$ and define 
$$b=\left\lceil\frac{3n}{q_\mu(x)}\right\rceil\quad\text{and}\quad \ell=\left\lfloor\frac{N}{b}\right\rfloor.$$
Theorem~\ref{th:prelim-point-capture} gives probability at least $1/2$
that $x$ belongs to the convex hull of $b$ independent random points. We
split the first $\ell b$ sample points into $\ell$ independent blocks. If $P_N$ does not contain $x$ then 
the convex hull of every block does not contain $x$. It follows that
$$r_N(x)\ls2^{-\ell}.$$
Since $q_\mu(x)\ls1$, we see that
$$b\ls\frac{3n}{q_\mu(x)}+1\ls\frac{4n}{q_\mu(x)},$$
and hence
$$\ell\gr\frac{Nq_\mu(x)}{4n}-1.$$
This proves the upper bound in \eqref{eq:pointwise-two-sided}.

Finally, \eqref{eq:shallow-capture} is a direct consequence of the lower bound in \eqref{eq:pointwise-two-sided} and the inequality $1-(1-y)^N \ls Ny$ for every $y \in [0,1]$.
\end{proof}

\medskip 

\noindent\textbf{\S~3.3. Estimates for $\mathbb E M_N$.} Theorem~\ref{th:depth-transforms} follows by integrating 
\eqref{eq:pointwise-two-sided} and relates $M_N$ and $w_\mu$ to the transforms $\Phi_{\mu,p}$.

\begin{theorem}\label{th:depth-transforms}
For every probability measure $\mu$, every $N\gr1$, every integer $p\gr1$, and every $a>0$,
\begin{align}
&\hspace*{-3cm} \mathbb{E}M_N\ls2\Phi_\mu(\kappa_nN), \label{eq:depth-transform-upper-mean}\\
&\hspace*{-3cm} \|M_N\|_{L^p}\ls2^{1/p}\Phi_{\mu,p}(\kappa_nN), \label{eq:higher-depth-transform}\\
&\hspace*{-3cm} \mathbb{P}\big(M_N\gr4\Phi_{\mu,p}(\kappa_nN)\big)\ls2^{-p}, \label{eq:higher-depth-transform-tail}\\
&\hspace*{-3cm} e^{-a}w_\mu(p/N)\ls \Phi_{\mu,p}(aN). \label{eq:Phi-p-universal-lower}
\end{align}
If $\mu$ has no atoms, then
\begin{equation}\label{eq:intro-depth-transform-mean}
 \Phi_\mu(2(\log2)N)\ls \mathbb{E}M_N\ls2\Phi_\mu(\kappa_nN).
\end{equation}
If, in addition, $w_\mu$ is $D$-doubling, then for every fixed $a>0$ there exists a constant $C_{a,D}>0$ such that, 
for all integers $N,p \gr1$,
\begin{equation}\label{eq:Phi-p-doubling-intro}
\Phi_{\mu,p}(aN) \ls C_{a,D}w_\mu(p/N).
\end{equation}
Combining \eqref{eq:Phi-p-universal-lower} with \eqref{eq:Phi-p-doubling-intro} we conclude that 
$$\Phi_{\mu,p}(aN)\approx_{a,D}w_\mu(p/N).$$
\end{theorem}

\begin{proof}[Proof of $\eqref{eq:depth-transform-upper-mean}$ and $\eqref{eq:intro-depth-transform-mean}$]
Fubini's theorem shows that
\begin{equation}\label{eq:missing-fubini}
\mathbb{E}M_N=\int r_N(x)\,d\mu(x).
\end{equation}
The upper bound in \eqref{eq:pointwise-two-sided} gives, for every probability measure,
$$\mathbb{E}M_N\ls2\Phi_\mu(\kappa_nN),$$
which proves \eqref{eq:depth-transform-upper-mean}.

Assume now that $\mu$ has no atoms. From Lemma~\ref{lem:depth-range} we have $q_\mu(x)\ls1/2$. The function
$q\mapsto \log(1-q)+2q\log2$ is concave on $[0,1/2]$ and vanishes at both endpoints. It follows that it is non-negative on $[0,1/2]$ and hence
$$(1-q)^N\gr e^{-2(\log2)Nq},\quad 0\ls q\ls1/2.$$
From the lower bound in \eqref{eq:pointwise-two-sided} and \eqref{eq:missing-fubini} we get
$$\Phi_\mu(2(\log2)N)\ls \mathbb{E}M_N.$$
Together with the upper bound, this proves \eqref{eq:intro-depth-transform-mean}.
\end{proof}

\begin{proof}[Proof of $\eqref{eq:higher-depth-transform}$--$\eqref{eq:Phi-p-doubling-intro}$]
Let $Y_1,\ldots,Y_p$ be independent points distributed according to $\mu$, independent of the sample defining $P_N$. Fubini's theorem shows that
$$\mathbb{E}M_N^p=\int \mathbb{P}(x_1,\ldots,x_p\notin P_N)\,d\mu(x_1)\cdots d\mu(x_p).$$
The event in the integrand is contained in $\{x_i\notin P_N\}$ for every $i$. By Lemma~\ref{lem:noncapture},
$$
\mathbb{P}(x_1,\ldots,x_p\notin P_N)
\ls \min_i r_N(x_i)
\ls 2\exp\left(-\kappa_nN\max_i q_\mu(x_i)\right).
$$
The random variables $q_\mu(Y_1),\ldots,q_\mu(Y_p)$ are independent and have distribution function $w_\mu$. Therefore, their maximum has distribution function $w_\mu^p$, and
$$
\mathbb{E}M_N^p\ls 2\int_{[0,1]}e^{-\kappa_nNt}\,d\bigl(w_\mu(t)^p\bigr).
$$
This proves \eqref{eq:higher-depth-transform}. By Markov's inequality,
$$
\mathbb{P}\bigl(M_N\gr4\Phi_{\mu,p}(\kappa_nN)\bigr)
\ls 2\,4^{-p}\ls 2^{-p},
$$
which proves \eqref{eq:higher-depth-transform-tail}.

To prove \eqref{eq:Phi-p-universal-lower}, set $t_0=p/N$. First, suppose that $t_0\ls1$. For $0\ls t\ls t_0$, we have $e^{-aNt}\gr e^{-ap}$. Thus,
$$
\Phi_{\mu,p}(aN)^p
\gr e^{-ap}w_\mu(t_0)^p.
$$
Now suppose that $t_0>1$. Then $w_\mu(t_0)=1$ and $d(w_\mu^p)$ is supported on $[0,1]$. Since $N<p$,
$$
\Phi_{\mu,p}(aN)^p
\gr e^{-aN}
\gr e^{-ap}.
$$
The two cases prove \eqref{eq:Phi-p-universal-lower} for every probability measure.

Assume that $\mu$ has no atoms and $w_\mu$ is $D$-doubling, and fix $a>0$. If $t_0\gr1/2$, then $w_\mu(t_0)=1$ and $\Phi_{\mu,p}(aN)\ls1$, which proves the upper bound in \eqref{eq:Phi-p-doubling-intro}. Assume $t_0<1/2$ and set $W=w_\mu(t_0)$. We decompose at the scales $t_0,2t_0,4t_0,\ldots$ and
applying Lemma~\ref{lem:polynomial-scale} we see that
$$\Phi_{\mu,p}(aN)^p \ls W^p+\sum_{j=0}^\infty e^{-ap2^j}w_\mu(2^{j+1}t_0)^p\ls W^p\left[1+\sum_{j=0}^\infty \left(D2^{\beta(j+1)}e^{-a2^j}\right)^p\right].$$
Since $p\gr1$, we get
$$\left[1+\sum_{j=0}^{\infty}A_j^p\right]^{1/p}\ls1+\sum_{j=0}^\infty A_j,$$
where $A_j=D2^{\beta(j+1)}e^{-a2^j}$, and the series converges. This proves the upper bound in \eqref{eq:Phi-p-doubling-intro}.
\end{proof}

Under the doubling condition, the transform comparison shows that $\mathbb{E}M_N\approx w_\mu(1/N)$.

\begin{theorem}\label{th:expectation}Assume that $\mu$ has no atoms and $w_\mu$ is $D$-doubling. Then for every $N\gr 1$,
\begin{equation}\label{eq:expectation}
\frac14 w_\mu(1/N) \ls \mathbb{E}M_N \ls A_{n,D}w_\mu(1/N),
\end{equation}
for some constant $A_{n,D}>0$.
\end{theorem}

\begin{proof}The upper bound follows from \eqref{eq:depth-transform-upper-mean} and Lemma~\ref{lem:Phi-doubling}. For the lower bound,
we note that
$$\Phi_\mu(2(\log2)N)\gr e^{-2\log2}w_\mu(1/N)=\frac14w_\mu(1/N)$$
and apply \eqref{eq:intro-depth-transform-mean}.
\end{proof}

Theorem~\ref{th:doubling-characterization} characterizes doubling of $w_\mu$.

\begin{theorem}\label{th:doubling-characterization}
Assume that $\mu$ has no atoms. The following are equivalent.
\begin{enumerate}
\item[{\rm (i)}] There exists a constant $D>0$ such that $w_\mu(2t)\ls D w_\mu(t)$ for every $0<t<1/2$.
\item[{\rm (ii)}] There exist $a,C>0$ and $N_0$ such that
$$\Phi_\mu(aN)\ls Cw_\mu(1/N),\quad N\gr N_0.$$
\item[{\rm (iii)}] There exist $C>0$ and $N_0$ such that
$$\mathbb{E}M_N\ls Cw_\mu(1/N),\quad N\gr N_0.$$
\item[{\rm (iv)}] There exist $C>0$ and $N_0$ such that
$$\mathbb{E}f_0(P_N)\ls CNw_\mu(1/N),\quad N\gr N_0.$$
\end{enumerate}
Under any of these conditions,
$$\mathbb{E}M_N\approx w_\mu(1/N)\quad\text{and}\quad \mathbb{E}f_0(P_N)\approx Nw_\mu(1/N),$$
for all sufficiently large $N$. The constants depend on the constants in the relevant condition and on $n$.
\end{theorem}

\begin{proof}Assume first that \textup{(i)} holds. From Lemma~\ref{lem:Phi-doubling} we get \textup{(ii)} for every $a>0$. From \eqref{eq:intro-depth-transform-mean} and Lemma~\ref{lem:Phi-doubling} we obtain \textup{(iii)}.

We next show that either \textup{(ii)} or \textup{(iii)} implies \textup{(i)}. Assume first that \textup{(ii)} holds. On the set $\{q_\mu\ls2/N\}$
we have
$$e^{-aNq_\mu}\gr e^{-2a}.$$
Hence, for every $N\gr N_0$,
\begin{equation}\label{eq:discrete-doubling-from-Phi}
w_\mu(2/N) \ls e^{2a}\Phi_\mu(aN) \ls L w_\mu(1/N), 
\end{equation}
where $L=e^{2a}C$. If \textup{(iii)} holds instead, then \eqref{eq:intro-depth-transform-mean} gives
$$\Phi_\mu(2(\log2)N)\ls Cw_\mu(1/N),$$
and using the same argument we get \eqref{eq:discrete-doubling-from-Phi} with $L=16C$.

Next we pass from $1/N$ to all small scales. Fix $0<t<1/N_0$ and set $N=\lfloor1/t\rfloor$. Then
$\frac1{N+1}<t\ls\frac1N$. Both $N$ and $N+1$ are in the range of \eqref{eq:discrete-doubling-from-Phi}. Therefore,
\begin{align*}
w_\mu(2t) &\ls w_\mu(2/N)\ls Lw_\mu(1/N)\\
&\ls Lw_\mu(2/(N+1)) \ls L^2w_\mu(1/(N+1)) \ls L^2w_\mu(t).
\end{align*}
If $1/N_0\ls t<1/2$ then Lemma~\ref{lem:depth-range} gives
$$w_\mu(2t)\ls1\ls N_0w_\mu(t).$$
Therefore, \textup{(i)} holds.

Next we compare \textup{(iii)} and \textup{(iv)}. If $\mu$ has no atoms then the sample points are distinct almost surely, 
and a sample point is a vertex precisely when it lies outside the convex hull of the other sample points. Efron's identity \eqref{eq:prelim-efron} gives
\begin{equation}\label{eq:efron-characterization}
 \mathbb{E}f_0(P_{N+1})=(N+1)\mathbb{E}M_N.
\end{equation}
If \textup{(iii)} holds, then
$$\mathbb{E}f_0(P_{N+1})\ls C(N+1)w_\mu(1/N)\ls C'(N+1)w_\mu(1/(N+1)),$$
where in the last step we use \textup{(i)}, which follows from \textup{(iii)}, and the fact that $1/N\ls 2/(N+1)$. This proves \textup{(iv)}. 
Conversely, if \textup{(iv)} holds, then \eqref{eq:efron-characterization} and monotonicity of $w_\mu$ give
$$\mathbb{E}M_N=\frac{\mathbb{E}f_0(P_{N+1})}{N+1}\ls Cw_\mu(1/(N+1))\ls Cw_\mu(1/N),$$
so \textup{(iii)} holds.

The  bounds for $\mathbb{E}M_N$ and $\mathbb{E}f_0(P_N)$ follow from Theorem~\ref{th:expectation}
and \eqref{eq:efron-characterization}. This completes the proof.
\end{proof}

\medskip 

\noindent\textbf{\S~3.5. Probability estimates for $M_N$.} 

\begin{theorem}\label{th:scale-tails}
Assume that $\mu$ has no atoms and $w_\mu$ is $D$-doubling. For every $N \gr 1$
\begin{equation}\label{eq:scale-low-tail}
\mathbb{P}\left(M_N\ls\frac12w_\mu(s/N)\right)\ls2s,\quad 0<s\ls 1/2,
\end{equation}
Moreover, there exists a constant $B_{n,D}>0$ such that for every integer $k\gr1$ and every $N \gr 1$
\begin{equation}\label{eq:scale-upper-tail}
\mathbb{P}\big(M_N\gr B_{n,D}w_\mu(k/N)\big)\ls2^{-k}.
\end{equation}
\end{theorem}

\begin{proof}We fix $s\in(0,1/2]$, set $t=s/N$, and define
$$Z_t=\mu(P_N\cap W_\mu(t)).$$
From \eqref{eq:shallow-capture} and Fubini's theorem we get
$$\mathbb{E}Z_t=\int_{W_\mu(t)}\mathbb{P}(x\in P_N)\,d\mu(x)\ls Nt\,w_\mu(t)=s w_\mu(t).$$
We also have
\begin{equation}\label{eq:missing-vs-Z}
M_N =\mu(P_N^c)\gr \mu(W_\mu(t)\setminus P_N)=w_\mu(t)-Z_t.
\end{equation}
Therefore,
$$\left\{M_N\ls\frac12w_\mu(t)\right\}\subseteq\left\{Z_t\gr\frac12w_\mu(t)\right\},$$
and using Markov's inequality we obtain \eqref{eq:scale-low-tail}.

For the upper bound, we fix an arbitrary integer $k\gr1$. Applying the tail estimate in Theorem~\ref{th:depth-transforms} 
with $p=k$ we get
$$\mathbb{P}\big(M_N\gr4\Phi_{\mu,k}(\kappa_nN)\big)\ls2^{-k}.$$
From the comparison \eqref{eq:Phi-p-doubling-intro} we see that
$$\Phi_{\mu,k}(\kappa_nN)\ls C_{n,D}w_\mu(k/N).$$
This proves \eqref{eq:scale-upper-tail}.
\end{proof}

Lemma~\ref{lem:polynomial-scale} converts these bounds to the scale $w_\mu(1/N)$.

\begin{corollary}\label{th:tails}
Assume that $\mu$ has no atoms and $w_\mu$ is $D$-doubling. There exist positive constants $C_{D}$ and $y_{D}$, such that for every $N\gr1$ and for $0<y\ls y_{D}$,
\begin{equation}\label{eq:low-tail}
\mathbb{P}(M_N\ls y w_N)\ls C_{D}y^{1/\beta}.
\end{equation}
Moreover, there exist constants $C_{n,d},c_{n,d}>0$ such that for $N \gr 3$ and $y\gr C_{n,D}$,
\begin{equation}\label{eq:up-tail}
\mathbb{P}(M_N\gr y w_N) \ls 2\exp(-c_{n,D}y^{1/\beta}).
\end{equation}
\end{corollary}

\begin{proof}For the lower tail bound, we set $s=(2Dy)^{1/\beta}$. For $y$ small enough we have $s\ls1/2$. From Lemma~\ref{lem:polynomial-scale} we get
$$w_N=w_\mu((1/s)(s/N))\ls D s^{-\beta}w_\mu(s/N),$$
so $w_\mu(s/N)/2\gr y w_N$. Then, from \eqref{eq:scale-low-tail} we obtain \eqref{eq:low-tail}.

For the upper bound, let $B=B_{n,D}$ be the constant in Theorem~\ref{th:scale-tails}. If $yw_N>1$, the event is empty. Otherwise $y\ls1/w_N\ls\min\{N,N^\beta\}$ by Lemma~\ref{lem:depth-range} and \eqref{eq:wet-power-lower}. We define
$$L_{n,D}=\max\{BD,3^\beta\}$$
and, if $y$ is greater than a constant depending only on $n,D$, we set
$$k=\left\lfloor\left(\frac{y}{L_{n,D}}\right)^{1/\beta}\right\rfloor \gr 1.$$
Then $k\ls N/3$. Lemma~\ref{lem:polynomial-scale} implies that
$$ B w_\mu(k/N) \ls BD k^\beta w_N \ls  y w_N.$$
Hence, \eqref{eq:scale-upper-tail} shows that
$$\mathbb{P}(M_N\gr yw_N)\ls2^{-k} \ls 2e^{-c_{n,D}y^{1/\beta}},$$
and the proof is complete.
\end{proof}

\medskip

\noindent\textbf{\S~3.6. Moments and limits of $M_n$.} Theorem~\ref{th:depth-transforms} provides positive moment bounds at the scale $w_\mu(p/N)$.

\begin{corollary}\label{cor:positive-moments}
Assume that $\mu$ has no atoms and $w_\mu$ is $D$-doubling.
There exists a constant $C_{n,D}>0$ such that, for every $p\gr1$ and every $N\gr1$,
\begin{equation}\label{eq:positive-moments}
\frac14 w_N \ls \|M_N\|_{L^p} \ls C_{n,D}w_\mu(p/N) \ls D C_{n,D}p^\beta w_N.
\end{equation}
In particular, for each fixed $p\gr1$,
$$ \mathbb{E}M_N^p\approx_{n,D,p}w_N^p.$$
\end{corollary}

\begin{proof}
The lower bound follows from $\|M_N\|_{L^p}\gr\mathbb{E}M_N$ and Theorem~\ref{th:expectation}. The last inequality follows from Lemma~\ref{lem:polynomial-scale}.

Assume first that $p$ is an integer. Theorem~\ref{th:depth-transforms} and \eqref{eq:Phi-p-doubling-intro} give
$$ \|M_N\|_{L^p} \ls2^{1/p}\Phi_{\mu,p}(\kappa_nN) \ls C_{n,D}w_\mu(p/N).$$
For a real $p\gr1$, let $r=\lceil p\rceil$. Then
$$ \|M_N\|_{L^p}\ls\|M_N\|_{L^r} \ls C_{n,D}w_\mu(r/N).$$
If $p\gr N/2$, then $w_\mu(p/N)=1$ and the bound follows from $M_N\ls1$. If $p<N/2$, then $r\ls2p$, and the doubling condition gives
$$ w_\mu(r/N)\ls w_\mu(2p/N)\ls D w_\mu(p/N).$$
This proves the middle inequality.
\end{proof}

Before considering inverse moments, we observe that $M_N$ is positive.

\begin{lemma}\label{lem:positive-missing}
If $\mu$ has no atoms then $M_N>0$ almost surely for every $N \gr 1$.
\end{lemma}

\begin{proof}
Choose some $u \in S^{n-1}$ for which the distribution of $Y=\langle u,X\rangle$ has no atoms. Such a vector $u$ exists by the argument in Lemma~\ref{lem:depth-range}. Let
$$ Y_{(N)}=\max_{1\ls i\ls N}\langle u,X_i\rangle.$$
Almost surely $Y_{(N)}$ is strictly below the essential supremum of $Y$. It follows that
$$ \mu(\{x:\langle u,x\rangle>Y_{(N)}\})>0$$
almost surely. The set $\{x:\langle u,x\rangle>Y_{(N)}\}$ is contained in $P_N^c$. Hence $M_N>0$ almost surely.
\end{proof}

Combining the positivity of $M_N$ with the lower tail estimate gives bounds for inverse moments.

\begin{corollary}\label{cor:negative-moments}
Assume that $\mu$ has no atoms and $w_\mu$ is $D$-doubling.
For every fixed $0<r<1/\beta$ there exists a constant $C_{D,r}>0$ such that, for every $N\gr1$
\begin{equation}\label{eq:negative-moments}
\mathbb{E}\left(\frac{w_N}{M_N}\right)^r\ls C_{D,r}.
\end{equation}
\end{corollary}

\begin{proof}[Proof of Corollary~$\ref{cor:negative-moments}$]Set $X=M_N/w_N$. Then
$$ \mathbb{E}X^{-r} \ls1+r\int_1^\infty s^{r-1}\mathbb{P}(X<s^{-1})\,ds.$$
For large $s$, Corollary~\ref{th:tails} bounds the integrand by a constant multiple of
$s^{r-1-1/\beta}$, which is integrable when $r<1/\beta$.
\end{proof}

Proposition~\ref{prop:zero-depth} identifies $\lim_N M_N$ for arbitrary $\mu$.

\begin{proposition}\label{prop:zero-depth}
Let $\mu$ be any Borel probability measure. Then for every $p\gr1$,
\begin{equation}\label{eq:zero-depth-limit}
M_N\to w_\mu(0)\quad\text{almost surely and in }L^p,
\end{equation}
as $N \to \infty$. In particular, $M_N\to0$ almost surely if and only if $w_\mu(0)=0$.
\end{proposition}

\begin{proof}If $q_\mu(x)=0$, then the lower bound in \eqref{eq:pointwise-two-sided} shows that $r_N(x)=1$ for every $N$.
From Fubini's theorem we get $\mu(P_N\cap\{q_\mu=0\})=0$ almost surely for all integers $N$. Thus $M_N\gr w_\mu(0)$ 
almost surely. If $q_\mu(x)>0$, the upper bound in \eqref{eq:pointwise-two-sided} shows that $r_N(x)\to0$, as $N \to \infty$. Applying the dominated convergence theorem for $\mathbb{E}M_N=\int r_N(x)\,d\mu(x)$, we get $\mathbb{E}M_N\to w_\mu(0)$. 
The sequence $M_N$ is non-increasing, bounded in $[0,1]$, and has an almost sure limit no smaller than
$w_\mu(0)$. Equality of the expected limits shows that this limit is $w_\mu(0)$ almost surely. From the
bounded convergence theorem we obtain $L^p$-convergence for every $p \gr 1$.
\end{proof}

We next give explicit one-dimensional formulas for probability measures on $\mathbb{R}$ that have no atoms.

\begin{proposition}\label{prop:one-dimensional-exact}
Let $\mu$ be a probability measure on $\mathbb R$ with no atoms, and let $N\gr2$. Then
$w_\mu(t)=2t$ for every $0\ls t\ls\frac12$, and $M_N\sim \operatorname{Beta}(2,N-1)$. 
In particular,
$$ \mathbb{E}M_N=\frac{2}{N+1}, \quad \mathbb{P}(M_N\gr x)=(1-x)^{N-1}\bigl(1+(N-1)x\bigr), \quad 0\ls x\ls1.$$
For every integer $1\ls p\ls N/2$,
\begin{equation}\label{eq:one-dimensional-moments}
 \frac{2}{3e}\frac{p}{N} \ls \|M_N\|_{L^p} \ls 2\frac{p}{N}.
\end{equation}
Moreover, for $1\ls y\ls N/2$,
\begin{equation}\label{eq:one-dimensional-tail}
 \left(1+\frac y2\right)e^{-2y} \ls \mathbb{P}(M_N\gr y/N) \ls (1+y)e^{-y/2}.
\end{equation}
Finally, $f_0(P_N)=2$ almost surely.
\end{proposition}

\begin{proof}Let $F$ be the distribution function of $\mu$. Since $\mu$ has no atoms, the variables
$U_i=F(X_i)$ are independent and uniform on $[0,1]$. Hence
$$ M_N=U_{(1)}+1-U_{(N)}.$$
The $N+1$ spacings of $[0.1]$, determined by the order statistics $U_{(1)},\ldots,U_{(N)}$, have the Dirichlet distribution with all parameters equal to one. 
The sum of the first and last spacings has the $\operatorname{Beta}(2,N-1)$ distribution. Thus, the stated mean and tail formula follow. Also,
$$ \mathbb{E}M_N^p =\frac{(p+1)!\,N!}{(N+p)!} =\frac{2\cdot3\cdots(p+1)}{(N+1)\cdots(N+p)}$$
for every integer $p\gr1$. If $p\ls N/2$, then
$$ \frac{(p!)^{1/p}}{N+p} \ls \|M_N\|_{L^p} \ls \frac{p+1}{N},$$
and \eqref{eq:one-dimensional-moments} follows from $(p!)^{1/p}\gr p/e$ and $N+p\ls3N/2$. For \eqref{eq:one-dimensional-tail},
we set $x=y/N$ in the exact tail formula and use
$$ e^{-2y}\ls (1-y/N)^{N-1}\ls e^{-y/2}, \quad 1\ls y\ls N/2.$$
Finally, the convex hull of at least two random points on the line has exactly two vertices almost surely, since $\mu$ has no atoms.
\end{proof}

Proposition~\ref{prop:one-dimensional-exact} shows that every non-atomic probability measure on $\mathbb{R}$ has doubling wet parts. Theorem~\ref{th:prelim-wet-doubling} implies that the same holds true for all log-concave probability measures. Proposition~\ref{prop:moment-curve-faces} gives another example. We close this section with one more distribution with the wet-part doubling property.

\begin{example}\label{ex:student-doubling}
    For $\beta>0$ consider the multivariate Student distribution $\mu_{\beta,n}$ with density $$f_{\beta,n}(x)=c_{\beta,n}\left(1+\frac{|x|^2}{\beta}\right)^{-(n+\beta)/2}.$$ Define the non-increasing functions $$T_{\beta,n}(r)=\mu_{\beta,n}(\{x: x_1 \gr r\}), \quad S_{\beta,n}(r)=\mu_{\beta,n}(\{x:|x| \gr r\})$$ for every $r \gr 0$. Rotational invariance shows that $q_{\mu_{\beta,n}}(x)= T_{\beta,n}(|x|)$ for every $x \in \mathbb{R}^n$. Therefore, if for some $t \in (0,1/2)$ we define $r_t$ to be the unique solution of the equation $T_{\beta,n}(r_t)=t$, the monotonicity of $T_{\beta,n}$ shows that $$w_{\mu_{\beta,n}}(t)=S(r_t).$$ The asymptotics $$T_{\beta,n}(r) \sim C_\beta r^{-\beta}, \quad S_{\beta,n}(r) \sim A_{\beta,n} r^{-\beta} \quad (r \to \infty)$$ imply that for some constants $m_{\beta,n},M_{\beta,n }>0$ we have that \begin{equation}\label{eq:wet-part-student}
        m_{\beta,n}t \ls w_{\mu_{\beta,n}}(t) \ls M_{\beta,n }t, \quad 0 \ls t \ls 1/2.
        \end{equation}Thus we have proved the wet-part doubling property.
\end{example}

\section{Vertices}\label{sec:vertices}

In this section we ask where the vertices of $P_N$ occur relative to the depth level $1/N$, and how their number fluctuates on that scale. A
localized version of Efron's identity gives the expected number of vertices in any Borel measurable region. Combined with the depth estimates
from Section~\ref{sec:wet-regularity}, it gives moment estimates and upper tails for $f_0(P_N)$, under wet-part doubling.

When $\mu$ has no atoms, the sampled points are distinct almost surely, and each one of them is a vertex precisely when it is outside 
the convex hull of the remaining sample. Therefore, Efron's identity \cite{Efron-1965} gives
\begin{equation}\label{eq:efron}
\mathbb{E}f_0(P_N)=N\,\mathbb{E}M_{N-1}.
\end{equation}
Then, from Theorem~\ref{th:depth-transforms} we get, without a doubling assumption,
\begin{equation}\label{eq:vertex-depth-transform}
N\Phi_\mu(2(\log2)(N-1))\ls \mathbb{E}f_0(P_N) \ls 2N\Phi_\mu(\kappa_n(N-1)), \quad N\gr2.
\end{equation}
For every $B\subseteq\mathbb R^n$ we denote by $V_N(B)$ the number of vertices of $P_N$ that belong to $B$. We will first show a localized version of Efron's identity and derive some estimates. Recall that $\kappa_n=\frac{\log2}{4n}$, as it was defined in \eqref{eq:prelim-rmk}.

\begin{theorem}\label{th:localized-vertices}
Let $\mu$ be any probability measure on $\mathbb R^n$ that has no atoms, $N\gr2$, and let $B\subseteq\mathbb R^n$ be a Borel set. Then,
\begin{equation}\label{eq:localized-vertex-identity}
\mathbb E V_N(B)=N\int_B\mathbb{P}(x\notin P_{N-1})\,d\mu(x),
\end{equation}
and, 
\begin{equation}\label{eq:localized-vertex-bounds}
N\int_B(1-q_\mu(x))^{N-1}\,d\mu(x)\ls\mathbb E V_N(B)\ls 2N\int_B e^{-\kappa_n(N-1)q_\mu(x)}\,d\mu(x).
\end{equation}
\end{theorem}

\begin{proof}
When $\mu$ has no atoms, $X_i$ is a vertex of $P_N$ if and only if it is not contained in the convex hull of the other $N-1$ sampled points.
We insert the indicator of $X_i\in B$, condition on $X_i$, and sum over $i$ to obtain \eqref{eq:localized-vertex-identity}.
The bounds in \eqref{eq:pointwise-two-sided} imply \eqref{eq:localized-vertex-bounds}.
\end{proof}

\begin{remark}\rm For every $\mu$ that has no atoms, every $N\gr1$ and every Borel set $B$,
$$\frac{\mathbb{E}V_{N+1}(B)}{\mathbb{E}f_0(P_{N+1})}=\frac{\mathbb{E}\mu(B\setminus P_N)}{\mathbb{E}M_N}.$$ Thus the normalized expected vertex intensity equals the normalized
expected measure $B\mapsto\mathbb{E}\mu(B\setminus P_N)$ after one sample insertion.
\end{remark}

We now use this localized identity to obtain some information about the distribution of the vertices in the level sets of $q_\mu$.

\begin{corollary}\label{cor:vertices-level-sets}
Let $\mu$ be any probability measure on $\mathbb R^n$ that has no atoms, and $N\gr2$. For every $t\gr0$,
\begin{equation}\label{eq:deep-vertices}
\mathbb{P}\big(\text{some vertex }v\text{ of }P_N\text{ satisfies }q_\mu(v)>t\big)\ls 2N e^{-\kappa_n(N-1)t}.
\end{equation}
In particular, for every $\delta \in (0,1)$ with probability at least $1-\delta$, all vertices are contained in $\{q_\mu\ls t_{N,\delta}\}$, where
$$t_{N,\delta}=\frac{\log(2N/\delta)}{\kappa_n(N-1)}.$$
Moreover, 
$$ \mathbb{P} \left(\operatorname{vert}(P_N)\subseteq\left\{q_\mu\ls\frac{\log(2N^3/\delta)}{\kappa_n(N-1)}\right\}\,\text{ for every }N\gr2\right) \gr 1-\delta.$$
\end{corollary}

\begin{proof}
With $B=\{q_\mu>t\}$, we want to obtain an upper bound for the probability $\mathbb{P}(V_N(B) \gr 1)$. The upper bound in \eqref{eq:localized-vertex-bounds} 
is at most $2Ne^{-\kappa_n(N-1)t}$. Applying Markov's inequality for $V_N(B)$ we get \eqref{eq:deep-vertices}.
Substituting $t_{N,\delta}$ we prove the assertion for fixed $N$. For the inclusions, we use \eqref{eq:deep-vertices} with
$t=\log(2N^3/\delta)/(\kappa_n(N-1))$ and sum over $N$. Then, the resulting failure probability is at most
$\delta\,\sum_{N\gr2}N^{-2}<\delta$.
\end{proof}

Now, we apply the localized identity to sets of depth at most $1/N$.

\begin{proposition}\label{prop:subcritical-vertex-localization}
Assume that $\mu$ has no atoms, $N\gr2$, and let $B$ be a Borel set contained in $\{q_\mu\ls1/N\}$. Then
\begin{equation}\label{eq:shallow-vertex-measure}
e^{-1}N\mu(B)\ls \mathbb{E}V_N(B)\ls N\mu(B).
\end{equation}
\end{proposition}

\begin{proof}
The lower bound of \eqref{eq:pointwise-two-sided} implies, when $q_\mu(x)\ls1/N$,
$$(1-1/N)^{N-1}\ls\mathbb{P}(x\notin P_{N-1})\ls1.$$
The left-hand side is at least $e^{-1}$. Integrating over $B$ and using \eqref{eq:localized-vertex-identity} we obtain \eqref{eq:shallow-vertex-measure}.
\end{proof}

\begin{corollary}\label{cor:vertices}
Assume that $\mu$ has no atoms and $w_\mu$ is $D$-doubling. There exists a constant $C_{n,D}>0$ such that for every $N \gr 2$,
\begin{equation}\label{eq:vertices}
\frac{N}{4}w_\mu(1/N) \ls \mathbb{E}f_0(P_N) \ls C_{n,D}Nw_\mu(1/N).
\end{equation}
\end{corollary}

\begin{proof}By \eqref{eq:efron} and Theorem~\ref{th:expectation},
$$\frac N4 w_\mu(1/(N-1)) \ls\mathbb{E}f_0(P_N) \ls A_{n,D}Nw_\mu(1/(N-1)).$$
Since
$$ \frac1N\ls\frac1{N-1}\ls\frac2N,$$
monotonicity yields the lower bound, while combined with the doubling property, it also bounds $w_\mu(1/(N-1))$ by $w_\mu(1/N)$ up to a factor depending only on $D$.
\end{proof}

For integers $v\gr0$ and $j\gr1$, we write
$$(v)_{(j)}=v(v-1)\cdots(v-j+1)$$
for the falling factorial, with $(v)_{(j)}=0$ when $v<j$.

\begin{lemma}\label{lem:vertex-factorial}
Assume that $\mu$ has no atoms and set $V_N=f_0(P_N)$. For every $N\gr2$ and every integer $1\ls j\ls N-1$, we have
\begin{equation}\label{eq:vertex-factorial-transform}
\mathbb{E}(V_N)_{(j)} \ls 2N^j\Phi_{\mu,j}\!\left(\kappa_n(N-j)\right)^j.
\end{equation}
If $w_\mu$ satisfies the $D$-doubling condition, there exists a constant $A_{n,D}>0$ such that, for every $N\gr2$ and every integer $1\ls j\ls N/2$,
\begin{equation}\label{eq:vertex-factorial}
\mathbb{E}(V_N)_{(j)} \ls \bigl(A_{n,D}Nw_\mu(j/N)\bigr)^j.
\end{equation}
\end{lemma}

\begin{proof}Since $X_j$ are exchangeable, we have
$$\mathbb{E}(V_N)_{(j)} =(N)_{(j)}\,\mathbb{P}\big(X_1,\ldots,X_j\text{ are all vertices of }P_N\big).$$
We define
$$ Q_{N-j}=\operatorname{conv}\{X_{j+1},\ldots,X_N\}.$$
If  $X_1,\ldots,X_j$ are all vertices of $P_N$, then they do not belong to $Q_{N-j}$. Conditioning on $Q_{N-j}$, 
the first $j$ points are independent and distributed according to $\mu$. It follows that
$$ \mathbb{P}\big(X_1,\ldots,X_j\text{ are all vertices}\big) \ls \mathbb{E}\bigl[(1-\mu(Q_{N-j}))^j\bigr] =\mathbb{E}M_{N-j}^j.$$
From Theorem~\ref{th:depth-transforms} and $(N)_{(j)}\ls N^j$ we get \eqref{eq:vertex-factorial-transform}.

Assume now that $w_\mu$ is $D$-doubling and $j\ls N/2$. Then $N-j\gr N/2$, and \eqref{eq:Phi-p-doubling-intro} implies that
$$ \Phi_{\mu,j}\!\left(\kappa_n(N-j)\right) \ls C_{n,D}w_\mu\!\left(\frac{j}{N-j}\right) \ls C_{n,D}w_\mu(2j/N) \ls C_{n,D}D w_\mu(j/N).$$
Substituting into \eqref{eq:vertex-factorial-transform} we obtain \eqref{eq:vertex-factorial}.
\end{proof}

The factorial estimate gives a tail bound for $f_0(P_N)$.

\begin{proposition}\label{prop:vertex-transform-tail}
Assume that $\mu$ has no atoms. Let $V_N=f_0(P_N)$. For every $N\gr2$ and every integer $1\ls j\ls N/2$,
\begin{equation}\label{eq:vertex-transform-tail}
 \mathbb{P}\big(V_N\gr8N\Phi_{\mu,j}\!\left(\kappa_n(N-j)\right)\big) \ls2^{-j}.
\end{equation}
\end{proposition}

\begin{proof}
Set
$$ S_j=N\Phi_{\mu,j}\!\left(\kappa_n(N-j)\right).$$
Since $j/(N-j)\ls1$, from Lemma~\ref{lem:depth-range} we have
$$ \Phi_{\mu,j}\!\left(\kappa_n(N-j)\right) \gr e^{-\kappa_n}w_\mu\!\left(\frac{j}{N-j}\right) \gr e^{-\kappa_n}\frac{j}{N-j}.$$
It follows that $8S_j\gr2j$. On the event $V_N\gr8S_j$,
$$ (V_N)_{(j)}\gr(V_N/2)^j\gr(4S_j)^j.$$
Then, using Lemma~\ref{lem:vertex-factorial} and Markov's inequality we get
$$ \mathbb{P}(V_N\gr8S_j) \ls \frac{2S_j^j}{(4S_j)^j} =2^{1-2j} \ls2^{-j}.$$
\end{proof}

For the proof of the next theorem we apply Proposition~\ref{prop:vertex-transform-tail} at varying orders.

\begin{theorem}\label{th:vertex-tail}
Assume that $\mu$ has no atoms and $w_\mu$ is $D$-doubling.
There exists a constant $B'_{n,D}>0$ such that, for every $N\gr2$ and every integer $1\ls k\ls N/2$,
\begin{equation}\label{eq:vertex-scale-tail}
 \mathbb{P}\big(f_0(P_N)\gr B'_{n,D}Nw_\mu(k/N)\big)\ls2^{-k}.
\end{equation}
For every $p\gr1$,
\begin{equation}\label{eq:vertex-moments}
 \frac{N}{4}w_\mu(1/N) \ls \|f_0(P_N)\|_{L^p} \ls C_{n,D}Nw_\mu(p/N) \ls DC_{n,D}p^\beta Nw_\mu(1/N).
\end{equation}
In addition, for $N \gr 3$
\begin{equation}\label{eq:vertex-tail}
 \mathbb{P}\big(f_0(P_N)\gr yNw_\mu(1/N)\big) \ls 2e^{-c_{n,D}y^{1/\beta}}, \quad y\gr C_{n,D},
\end{equation} where $c_{n,D},C_{n,D}$ are positive constants.
\end{theorem}

\begin{proof}We write $V_N=f_0(P_N)$. Fix $1\ls k\ls N/2$. Applying Proposition~\ref{prop:vertex-transform-tail} and \eqref{eq:Phi-p-doubling-intro}
with $p=k$, $N$ replaced by $N-k$, and $a=\kappa_n$, we obtain
$$ \mathbb{P}\big(V_N\gr C_{n,D}Nw_\mu(k/(N-k))\big)\ls2^{-k}.$$
Since $k/(N-k)\ls2k/N$, from the doubling condition we get \eqref{eq:vertex-scale-tail} after adjusting the constant.

We next prove the upper moment bound. Let $B'_{n,D}$ be a constant for which \eqref{eq:vertex-scale-tail} holds, 
enlarged if necessary so that $B'_{n,D}\gr4$. If $p\gr N/4$, then $V_N\ls N$ and $w_\mu(p/N)\gr1/4$, and hence
$$ \|V_N\|_{L^p}\ls4Nw_\mu(p/N).$$
Assume that $1\ls p<N/4$. For $j \gr 0$, set $k_j=\lceil2^jp\rceil$ and let $J$ be the first index such that $k_J\gr N/B'_{n,D}$. Observe that by its definition $$\frac{k_J}{N} \ls 2\max\left\{ \frac{p}{N},\frac{1}{B'_{n,D}}\right\}\ls \frac{1}{2},$$ and for $j \gr 0$ set
$$ T_j=B'_{n,D}Nw_\mu(k_j/N).$$
Since Lemma~\ref{lem:depth-range} implies $w_\mu(s)\gr s$
for $0\ls s\ls1$, the choice $k_J\gr N/B'_{n,D}$ gives
$$T_J\gr B'_{n,D}k_J\gr N\gr V_N.$$
Moreover, \eqref{eq:vertex-scale-tail} gives
$$ \mathbb{P}(V_N>T_j)\ls2^{-k_j}, \quad j<J.$$
Since $k_j\ls2^{j+1}p$ for every $j \gr 0$, Lemma~\ref{lem:polynomial-scale} implies that
$$ T_{j} \ls C_{n,D}2^{\beta(j+1)}Nw_\mu(p/N), \quad 0\ls j \ls J.$$
Partitioning the range of $V_N$ into the intervals $(T_j,T_{j+1}]$ and using the tail-integral formula, we obtain
\begin{align*}
\mathbb{E}V_N^p &\ls T_0^p+\sum_{j=0}^{J-1}T_{j+1}^p\mathbb{P}(V_N>T_j)\\
&\ls \bigl(C_{n,D}Nw_\mu(p/N)\bigr)^p\left[D^p+\sum_{j=0}^\infty 2^{\beta p(j+2)}2^{-2^jp}\right].
\end{align*}
The $p$-th root of the bracket is bounded uniformly for $p\gr1$. Indeed, setting $a_j=2^{\beta(j+2)-2^j}$, we get
$$\left(D^p+\sum_{j=0}^\infty a_j^p\right)^{1/p}\ls D+\sum_{j=0}^\infty a_j<\infty.$$
It follows that
$$ \|V_N\|_{L^p}\ls C_{n,D}Nw_\mu(p/N).$$
The last inequality in \eqref{eq:vertex-moments} follows from Lemma~\ref{lem:polynomial-scale}. The moment lower bound follows from Corollary~\ref{cor:vertices}. 

Finally, \eqref{eq:vertex-tail} follows from \eqref{eq:vertex-scale-tail} exactly as in the proof of Corollary~\ref{th:tails}.
\end{proof}

\section{Face numbers and random hyperplanes}\label{sec:faces}

For a measure with doubling wet parts, vertex estimates and the classical Upper Bound Theorem provide bounds for every face number, but their powers
are not generally linear. We begin with these results and a sharp singular example. We then establish a sufficient condition for all the expected face numbers to grow linearly.

\subsection{General doubling measures: bounds and sharpness}
We first remind that, for $n \gr 2$ and $0 \ls k \ls n-1$, in \eqref{eq:prelim-rmk} we have defined
$$r_{n,k}=\min\{k+1,\lfloor n/2\rfloor\}$$
\begin{corollary}\label{cor:face-bounds}
Assume that $\mu$ is hyperplane-null and $w_\mu$ is $D$-doubling. For every $n \gr 2$ and every $0\ls k\ls n-1$, there exist constants
$ C_{n,D,k}\gr c_{k}>0$ such that for every $N \gr n+1$,
\begin{equation}\label{eq:face-bounds}
c_{k}Nw_\mu(1/N) \ls\mathbb{E}f_k(P_N) \ls C_{n,D,k}\bigl(Nw_\mu(1/N)\bigr)^{r_{n,k}}.
\end{equation}
If $n=2$ or $n=3$, then
\begin{equation}\label{eq:lowdim-faces}
\mathbb{E}f_k(P_N)\approx_{n,D,k}Nw_\mu(1/N)
\end{equation}
for every $0\ls k\ls n-1$.
\end{corollary}

\begin{proof}The sample is in general position almost surely, so $P_N$ is an $n$-dimensional simplicial polytope almost surely 
when $N\gr n+1$. We write $V_N=f_0(P_N)$.

Every vertex of a simplicial $n$-polytope belongs to some $k$-face, while each $k$-face has $k+1$ vertices.  Counting these incidences we get 
$f_k(P)\gr f_0(P)/(k+1)$ (recall~\eqref{eq:prelim-lbt}). Corollary~\ref{cor:vertices} now gives the lower bound.

For any $n$-polytope $P$ with $v$ vertices, the Upper Bound Theorem (see~\eqref{eq:prelim-ubt}) states that $f_k(P)\ls C_{n,k}v^{r_{n,k}}$. Then, Theorem~\ref{th:vertex-tail} gives the upper bound. For $n=2,3$, we have that $r_{n,k}=1$ for every $k$.
\end{proof}

The Upper Bound Theorem also provides estimates for higher moments and upper tails.

\begin{theorem}\label{th:all-face-moments}
Let $n\gr2$ and $0\ls k\ls n-1$.
Assume that $\mu$ is hyperplane-null and $w_\mu$ is $D$-doubling. Then for every $N\gr n+1$ and every $p\gr1$,
\begin{equation}\label{eq:all-face-moments-general}
\|f_k(P_N)\|_{L^p}\ls C_{n,k,D}\bigl[Nw_\mu(r_{n,k}p/N)\bigr]^{r_{n,k}}.
\end{equation}
Moreover, there exist constants $b_{k},d_{n,D}>0$ such that
\begin{equation}\label{eq:face-positive-probability}
\mathbb{P}\big(f_k(P_N)\gr b_{k}Nw_\mu(1/N)\big)\gr d_{n,D}.
\end{equation}
\end{theorem}

\begin{proof}
Set $r=r_{n,k}$. By \eqref{eq:prelim-ubt},
$$f_k(P_N)\ls C_{n,k}V_N^r.$$
Therefore,
$$\|f_k(P_N)\|_{L^p}\ls C_{n,k}\|V_N\|_{L^{rp}}^r.$$
Applying Theorem~\ref{th:vertex-tail} with moment parameter $rp$ we get \eqref{eq:all-face-moments-general}.

For the lower bound, \eqref{eq:prelim-lbt} gives
$$f_k(P_N)\gr c_kV_N.$$
By Theorem~\ref{th:vertex-tail},
$$\mathbb{E}V_N\gr cNw_\mu(1/N),\qquad\mathbb{E}V_N^2\ls C_{n,D}[Nw_\mu(1/N)]^2.$$
From the Paley--Zygmund inequality we have
$$\mathbb{P}\left(V_N\gr\frac12\mathbb{E}V_N\right)\gr\frac{(\mathbb{E}V_N)^2}{4\mathbb{E}V_N^2}\gr d_{n,D}>0.$$
Together with the lower bound for $f_k(P_N)$, this proves \eqref{eq:face-positive-probability}.
\end{proof}

A measure may be singular with respect to Lebesgue measure, assign zero measure to every hyperplane, and satisfy the wet-part doubling condition. The following example shows that the exponent $r_{n,k}$ cannot be decreased under the doubling condition alone.

\begin{proposition}\label{prop:moment-curve-faces}
Let $n\gr2$, and let $\mu$ be the push-forward of the Lebesgue measure on $[0,1]$ under the moment curve
$$\gamma_n(t)=(t,t^2,\ldots,t^n).$$
Then $\mu$ is hyperplane-null and
$$w_\mu(t)=1,\qquad t\gr0.$$
In particular, $w_\mu$ is doubling with any constant $D>1$. For every $N\gr n+1$, the random polytope $P_N$ is almost
surely a cyclic $n$-polytope with $N$ vertices, and
\begin{equation}\label{eq:moment-curve-faces}
f_k(P_N)\approx_{n,k}N^{r_{n,k}},\qquad 0\ls k\ls n-1.
\end{equation}
\end{proposition}

\begin{proof}
Every hyperplane meets the moment curve in at most $n$ points, since the intersection is determined by the zeros of a non-zero
polynomial of degree at most $n$. Thus, $\mu$ is hyperplane-null.

Fix $t_0\in[0,1]$. For $x=\gamma_n(t)$ we have
$$x_2-2t_0x_1=(t-t_0)^2-t_0^2.$$
Hence, the half-space
$$H_{t_0}=\{x:x_2-2t_0x_1\ls-t_0^2\}$$
meets the moment curve only at $\gamma_n(t_0)$. Since $\mu$ has no atoms, we have $\mu(H_{t_0})=0$ and therefore
$q_\mu(\gamma_n(t_0))=0$. This shows that
$$w_\mu(t)=1,\qquad t\gr0.$$

Finally, the sampled parameters are almost surely distinct, so $P_N$ is a cyclic polytope $C(N,n)$. The classical estimates
for the face numbers of cyclic polytopes (see \cite{Ziegler-1995})
give
$$f_k(P_N)\approx_{n,k}N^{r_{n,k}},\qquad 0\ls k\ls n-1.$$
\end{proof}

\subsection{A random hyperplane criterion for facets}

The previous example shows that the doubling condition alone does not imply that the expected number of faces is of order $Nw_\mu(1/N)$ when $n\gr4$. We now give a condition on the distribution of random hyperplanes that is equivalent to such an estimate for facets.

Let $n\gr2$, and suppose that $\mu$ is hyperplane-null. Let $X_1,\ldots,X_n$ be independent random points with distribution $\mu$, and define
$$H_X=\operatorname{aff}\{X_1,\ldots,X_n\}.$$
Almost surely, $H_X$ is an $(n-1)$-dimensional hyperplane. Let $H_X^+$ and $H_X^-$ be the two closed half-spaces with boundary $H_X$, and define
\begin{equation}\label{eq:facet-hyperplane-distribution}
T_\mu(X_1,\ldots,X_n)
=\min\{\mu(H_X^+),\mu(H_X^-)\},
\qquad
G_\mu(t)=\mathbb{P}(T_\mu(X_1,\ldots,X_n)\ls t),
\quad 0\ls t\ls\tfrac12.
\end{equation}
Since $\mu(H_X)=0$, we have $\mu(H_X^+)+\mu(H_X^-)=1$.

\begin{theorem}\label{th:facet-criterion}
Let $n\gr2$, and suppose that $\mu$ is hyperplane-null. Then, for $N\gr n+1$,
\begin{equation}\label{eq:exact-facet-formula}
\mathbb{E}f_{n-1}(P_N)
=\binom Nn\int_{[0,1/2]}
\bigl[(1-s)^{N-n}+s^{N-n}\bigr]\,dG_\mu(s).
\end{equation}
If, in addition, $w_\mu$ is $D$-doubling, the following conditions are equivalent:
\begin{align}
G_\mu(t)&\ls C\,t^{n-1}w_\mu(t),
\quad 0<t<t_0,\label{eq:facet-criterion-small}\\
\mathbb{E}f_{n-1}(P_N)&\ls C'Nw_\mu(1/N),
\quad N\gr N_0.\label{eq:facet-criterion-expectation}
\end{align}
If these conditions hold, then, for every $0\ls k\ls n-1$,
\begin{equation}\label{eq:facet-criterion-all-faces}
\mathbb{E}f_k(P_N)\approx_{n,D,C,k}Nw_\mu(1/N)
\end{equation}
for all sufficiently large $N$.
\end{theorem}

\begin{proof}
Since $\mu$ assigns zero measure to every hyperplane, the sampled points are almost surely in general position. Thus, $X_1,\ldots,X_n$ span a facet of $P_N$ if and only if all the remaining $N-n$ points lie in one of the two half-spaces determined by $H_X$. The two events are disjoint almost surely. Conditioning on $X_1,\ldots,X_n$ and summing over the $\binom Nn$ choices of $n$ points gives \eqref{eq:exact-facet-formula}.

Suppose first that \eqref{eq:facet-criterion-small} holds. For $N\gr2n$ and $0\ls s\ls1/2$, we have
$$(1-s)^{N-n}+s^{N-n}\ls2e^{-Ns/2}.$$
Therefore,
$$\mathbb{E}f_{n-1}(P_N)\ls2\binom Nn\int_{[0,1/2]}e^{-Ns/2}\,dG_\mu(s).$$
For sufficiently large $N$, we have $1/N<t_0$. Hence,
$$\int_{[0,1/N]}e^{-Ns/2}\,dG_\mu(s)\ls G_\mu(1/N)\ls \frac{C}{N^{n-1}}w_\mu(1/N).$$

We estimate the integral over $[1/N,1/2]$ using dyadic intervals. Let $J$ be the largest non-negative integer such that
$$\frac{2^{J+1}}{N}<t_0.$$
For $0\ls j\ls J$, the doubling condition and \eqref{eq:facet-criterion-small} give
\begin{align*}
\int_{[2^j/N,\,2^{j+1}/N)}e^{-Ns/2}\,dG_\mu(s) &\ls e^{-2^{j-1}}G_\mu(2^{j+1}/N)\\
&\ls Ce^{-2^{j-1}}\left(\frac{2^{j+1}}{N}\right)^{n-1}w_\mu(2^{j+1}/N)\\
&\ls CD^{j+1}e^{-2^{j-1}}\left(\frac{2^{j+1}}{N}\right)^{n-1}w_\mu(1/N).
\end{align*}
By the definition of $J$,
$$\frac{2^{J+1}}{N}\gr\frac{t_0}{2}.$$
Consequently,
$$\int_{[2^{J+1}/N,\,1/2]}e^{-Ns/2}\,dG_\mu(s)\ls e^{-Nt_0/4}.$$
Since
$$\sum_{j=0}^\infty D^{j+1}2^{(j+1)(n-1)}e^{-2^{j-1}}<\infty,$$
summing these estimates and using $\binom Nn\ls N^n$ we get
$$\mathbb{E}f_{n-1}(P_N)\ls C_{n,D,C}Nw_\mu(1/N)+2N^ne^{-Nt_0/4}.$$
For sufficiently large $N$,
$$N^ne^{-Nt_0/4}\ls1.$$
Also, $w_\mu(1/N)\gr1/N$, since $\mu$ is hyperplane-null. Thus,
$$1\ls Nw_\mu(1/N).$$
This proves \eqref{eq:facet-criterion-expectation}.

Conversely, suppose that \eqref{eq:facet-criterion-expectation} holds for $N\gr N_0$. If $N\gr2n$ and $0\ls s\ls1/N$, then
$$(1-s)^{N-n}+s^{N-n}\gr(1-1/N)^N\gr\frac14.$$
Also,
$$\binom Nn\gr\frac{N^n}{2^n n!}.$$
By \eqref{eq:exact-facet-formula},
$$G_\mu(1/N)\ls C_nN^{-n}\mathbb{E}f_{n-1}(P_N)\ls \widetilde C_nN^{-(n-1)}w_\mu(1/N)$$
for every $N\gr\max\{N_0,2n\}$.

Choose $t_0>0$ such that
$$\lfloor1/t_0\rfloor\gr\max\{N_0,2n\}.$$
For $0<t<t_0$, set $N=\lfloor1/t\rfloor$. Then
$$t\ls\frac1N\ls2t.$$
By monotonicity of $G_\mu$ and the doubling condition,
\begin{align*}
G_\mu(t) &\ls G_\mu(1/N)\ls \widetilde C_nN^{-(n-1)}w_\mu(1/N)\\
&\ls 2^{n-1}\widetilde C_n t^{n-1}w_\mu(2t)\ls 2^{n-1}D\widetilde C_n t^{n-1}w_\mu(t).
\end{align*}
This proves \eqref{eq:facet-criterion-small}.

Finally, $P_N$ is almost surely simplicial. Each facet contains exactly $\binom n{k+1}$ $k$-faces, and every $k$-face belongs to at least one facet. Therefore,
$$f_k(P_N)\ls\binom n{k+1}f_{n-1}(P_N).$$
Taking expectations and using \eqref{eq:facet-criterion-expectation} we get
$$\mathbb{E}f_k(P_N)\ls C_{n,D,C,k}Nw_\mu(1/N).$$
The corresponding lower bound follows from Corollary~\ref{cor:face-bounds}. This proves \eqref{eq:facet-criterion-all-faces}.
\end{proof}

Theorem~\ref{th:logconcave-random-hyperplanes} shows that all log-concave measures satisfy \eqref{eq:facet-criterion-small}. Next we provide another such example.

\begin{example}\label{ex:student-criterion}\rm 
Consider the Student distribution $\mu_{\beta,n}$ from Example~\ref{ex:student-doubling}. Let $X_1,\ldots,X_n$ be independent random vectors distributed according to $\mu_{\beta,n}$. If $H_X=\{x: \langle u,x \rangle=a\}$ for some $u \in S^{n-1}$ and $a \in \mathbb{R}$, then rotational invariance shows that $$\min\{\mu_{\beta,n}(H_X^+), \mu_{\beta,n}(H_X^-)\}=T_{\beta,n}(|a|).$$ Moreover, since $X_i \in H_X$ we have that $|a| \ls|X_i|$ for every $1 \ls i \ls n$. Therefore, independence gives $$G_{\mu_{\beta,n}}(t)=\mathbb{P} (|a| \gr r_t) \ls \mu_{\beta,n}(\{x:|x| \gr r_t\})^n= w_{\mu_{\beta,n}}(t)^n$$ for every $0 \ls t \ls 1/2$. The upper bound from \eqref{eq:wet-part-student} yields \eqref{eq:facet-criterion-small}.
\end{example}

\section{Log-concave consequences}\label{sec:logconcave}

We now apply our general estimates to log-concave probability measures, obtaining bounds for the missing measure and the expected number of $k$-faces. To this end, we use the results of \cite{Giannopoulos-Pafis-wet,Pafis-caps}.

Recall that when $\mu$ is log-concave, the derived bound in Theorem~\ref{th:prelim-wet-doubling} gives for every $\varepsilon \in (0,1)$
\begin{equation}\label{eq:logconcave-doubling-proved}
w_\mu(\lambda t)\ls A_\varepsilon^n\lambda^{1+\varepsilon}w_\mu(t),\quad \lambda>1,\quad 0<t<1/\lambda,
\end{equation}
where $A_\varepsilon\gr1$. For $\varepsilon=1/2$, this establishes a common doubling constant $D_n\ls A^n2^{3/2}$, for some $A \gr 1$, independently of $\mu$.

\begin{corollary}\label{cor:logconcave-summary}
Fix $n\gr1$. There exist constants $C_n >c_n>0$, such that every log-concave probability measure
$\mu$ on $\mathbb R^n$ satisfies, for $N \gr 2$,
\begin{align*}
\frac{1}{4}w_\mu(1/N)&\ls\mathbb E M_N\ls C_nw_\mu(1/N),\\
\frac{N}{4}w_\mu(1/N)&\ls\mathbb E f_0(P_N)\ls C_nNw_\mu(1/N).
\end{align*}
For $p\gr1$ we also have
$$\|M_N\|_{L^p}\ls C_n w_\mu(p/N)\quad\text{and}\quad\|f_0(P_N)\|_{L^p}\ls C_nNw_\mu(p/N).$$
\end{corollary}

\begin{proof}Considering \eqref{eq:logconcave-doubling-proved}, we apply Theorem~\ref{th:expectation}, Corollary~\ref{cor:vertices}, Corollary~\ref{cor:positive-moments} and Theorem~\ref{th:vertex-tail}. All log-concave distributions have no atoms, as they have a density.
\end{proof}

Theorem~\ref{th:logconcave-absolute-moments} gives absolute bounds for the moments of $M_N$ and $f_0(P_N)$.

\begin{theorem}\label{th:logconcave-absolute-moments}
Set $\alpha_n=2/(n+1)$. There exists a constant $B_n>0$ such that for every log-concave probability measure $\mu$, every $N\gr2$ and $p\gr1$,
\begin{equation}\label{eq:logconcave-absolute-moments}
\|M_N\|_{L^p}\ls B_n(p/N)^{\alpha_n},\quad\|f_0(P_N)\|_{L^p}\ls B_n N^{1-\alpha_n}p^{\alpha_n}.
\end{equation}
Consequently, for each integer $k\gr1$,
$$\mathbb{P}(M_N\gr eB_n(k/N)^{\alpha_n})\ls e^{-k}.$$
The exponent $\alpha_n$ in these bounds is optimal for each fixed dimension $n$.
\end{theorem}

\begin{proof}
By \eqref{eq:prelim-wet-absolute} we have $w_\mu(t)\ls A_n t^{\alpha_n}$ for $t>0$. Inserting this estimate into Corollary~\ref{cor:logconcave-summary} yields \eqref{eq:logconcave-absolute-moments}.
Markov's inequality applied to the $k$-th moment gives the tail bound.
Optimality follows from the wet-part asymptotics of a smooth convex body and \cite[Corollay~2.9]{Vu-2005}.
\end{proof}

\begin{corollary}\label{cor:near-linear-small-ball}
Let $n\gr2$ and $\varepsilon \in (0,1)$. There exists a positive constant $A_{n,\varepsilon}$, such that
for every log-concave probability measure $\mu$, every $N\gr 2$ and $u \gr e$,
\begin{equation}\label{eq:lc-missing-upper-tail}
\mathbb{P}\!\left(M_N\gr A_{n,\varepsilon} u\,w_\mu(1/N)\right)\ls \exp\!\left(-\tfrac1eu^{1/(1+\varepsilon)}\right).
\end{equation}
Moreover, there exist $C_{n,\varepsilon}, y_{n,\varepsilon}>0$ such that for every log-concave $\mu$, every $N \gr 2$ and $0<y\ls y_{n,\varepsilon}$
\begin{equation}\label{eq:near-linear-small-ball}
 \mathbb{P}(M_N\ls y\,w_\mu(1/N)) \ls C_{n,\varepsilon}y^{1/(1+\varepsilon)}.
\end{equation}
Consequently, for every $0<r<1$,
\begin{equation}\label{eq:near-linear-negative-moments}
 \sup_{\substack{\mu\text{ log-concave}\\
 N\gr 2}}\mathbb E\left(\frac{w_\mu(1/N)}{M_N}\right)^r \ls B_{n,r},
\end{equation}
for some constant $B_{n,r}>0$.
\end{corollary}

\begin{proof}
The moment bound in Corollary~\ref{cor:logconcave-summary} and \eqref{eq:logconcave-doubling-proved} yield
$\|M_N\|_{L^p}\ls A_{n,\varepsilon} p^{1+\varepsilon}w_\mu(1/N)$ for $p\gr1$. For $u \gr e$, Markov's inequality applied to the $p$-th moment, with $p =(u/e)^{1/(\varepsilon+1)}$, gives \eqref{eq:lc-missing-upper-tail}. From \eqref{eq:logconcave-doubling-proved} we have that, for $0<s\ls1/2$ and $\varepsilon>0$, 
$$w_\mu(1/N)\ls A_{n,\varepsilon} s^{-(1+\varepsilon)}w_\mu(s/N).$$ 
Choose $s=(2A_{n,\varepsilon}y)^{1/(1+\varepsilon)}\ls1/2$, if $0<y \ls y_{n,\varepsilon}$. Then $yw_\mu(1/N)\ls\tfrac12 w_\mu(s/N)$, so
\eqref{eq:scale-low-tail} gives $\mathbb{P}(M_N\ls yw_\mu(1/N))\ls2s$. The upper bound for the inverse moment follows by integrating \eqref{eq:near-linear-small-ball}, as in Corollary~\ref{cor:negative-moments}. We note that
for given $r<1$, we choose $\varepsilon>0$ so that $r<1/(1+\varepsilon)$.
\end{proof}

For uniform samples from a convex body in $\mathbb{R}^n$, B\'ar\'any \cite{Barany-1989} proved that
$$ \mathbb{E}f_k(P_N)\approx_n Nw_\mu(1/N)$$
for every $0\ls k\ls n-1$. We extend these estimates to every log-concave probability measure on $\mathbb{R}^n$.

\begin{theorem}
Let $n \gr 2$ and $0 \ls k \ls n-1$. If $\mu$ is a log-concave probability measure on $\mathbb{R}^n$ and $N \gr N_n$ then $$\mathbb{E}f_k(P_N) \approx_{n,k} Nw_\mu(1/N).$$
\end{theorem}

\begin{proof}
By Theorem~\ref{th:prelim-wet-doubling}, the doubling constant $D_n$ for $w_\mu$ depends only on $n$. Let $b_\mu$ be the barycenter of $\mu$. Gr\"unbaum's inequality gives $q_\mu(b_\mu)\gr e^{-1}$ (see, for example, \cite{Fradelizi-Langharst-Liu-MarinSola-Tang-2026}), and hence $\sup_x q_\mu(x)\gr e^{-1}$. Theorem~\ref{th:logconcave-random-hyperplanes} therefore gives 
$$G_\mu(t)\ls C_n t^{n-1}w_\mu(t),\qquad 0<t<e^{-1},$$
with $C_n$ independent of $\mu$. Applying Theorem~\ref{th:facet-criterion} with these constants gives the upper bound for $\mathbb{E}f_k(P_N)$, for all $N\gr N_n$ with $N_n$ depending only on $n$. The lower bound follows from Corollary~\ref{cor:face-bounds}.
\end{proof}

The linear expected face bound does not by itself control higher moments. The general inequalities nevertheless give the following
uniform estimates for log-concave distributions. In dimensions where $r_{n,k}>1$, the power of $Nw_\mu(1/N)$ is not claimed to be optimal.

\begin{proposition}\label{prop:lc-face-moments}
Let $n\gr2$, $0\ls k\ls n-1$, and $\varepsilon \in (0,1)$. There exists a constant $C_{n,k,\varepsilon}>0$ such that for every log-concave probability measure $\mu$ on $\mathbb{R}^n$, $N\gr n+1$ and $p\gr1$,
\begin{equation}\label{eq:all-face-moments-lc}
\|f_k(P_N)\|_{L^p}\ls C_{n,k,\varepsilon}\min\!\left\{ p^{(1+\varepsilon)r_{n,k}}[Nw_\mu(1/N)]^{r_{n,k}},N^{(1-\alpha_n)r_{n,k}}p^{\alpha_n r_{n,k}}\right\},\quad\alpha_n=\frac{2}{n+1}.
\end{equation}
Moreover, for every $u\gr e$,
\begin{equation}\label{eq:all-face-upper-tail}
\mathbb{P}\!\left(f_k(P_N)>C_{n,k,\varepsilon}u[Nw_\mu(1/N)]^{r_{n,k}}\right)\ls \exp\!\left(-\tfrac1e u^{\frac{1}{(1+\varepsilon)r_{n,k}}}\right).
\end{equation}
\end{proposition}

\begin{proof} Se set $r=r_{n,k}$. The doubling estimate \eqref{eq:logconcave-doubling-proved} gives $w_\mu(rp/N)\ls A_{n,\varepsilon}(rp)^{1+\varepsilon}w_\mu(1/N)$ when $rp<N$.
For $rp\gr N$, the same inequality follows from $w_\mu(rp/N)=1$, $w_\mu(1/N)\gr1/N$, and $rp\gr N$.
Substitution into \eqref{eq:all-face-moments-general} gives the first bound. The absolute wet-part estimate \eqref{eq:prelim-wet-absolute}
gives the second bound. Markov's inequality applied to the $p$-th moment, with $p=(u/e)^{\frac{1}{(1+\varepsilon)r}}$ yields the tail estimate for $u \gr e$.
\end{proof}

Next, we use the relative wet part bounds to estimate the depth of vertices. Recall first the definition of the normalized vertex intensity given in \eqref{eq:prelim-vertex-intensity}.

\begin{theorem}\label{th:lc-vertex-depth-profile}
Fix $n\gr1$, $\varepsilon \in (0,1)$ and set $\alpha_n=2/(n+1)$. There exist $N_n\gr2$ and constants $c_{n,\varepsilon},C_n>0$, with the following property. For every log-concave probability measure $\mu$ on $\mathbb R^n$ and $N\gr N_n$ we have
\begin{align}
c_{n,\varepsilon} s^{1+\varepsilon}\ls\Pi_{\mu,N}([0,s])&\ls C_n s^{\alpha_n} \quad(0<s\ls1),\label{eq:vertex-depth-near-zero}\\
\Pi_{\mu,N}((u,\infty))&\ls C_n e^{-c_n u}\quad(u>0).\label{eq:vertex-depth-large}
\end{align}
There exist also constants $s_n,b_n\in(0,1)$, such that
\begin{equation}\label{eq:vertex-depth-annulus}
 \Pi_{\mu,N}((s_n,1])\gr b_n.
\end{equation}
It follows that, for every $p>0$ and every $0<r<\alpha_n$,
\begin{equation}\label{eq:vertex-depth-moments}
\sup_{\mu,N\gr N_n}\int_0^\infty z^p\,d\Pi_{\mu,N}(z)<\infty,\quad \sup_{\mu,N\gr N_n}\int_0^\infty z^{-r}\,d\Pi_{\mu,N}(z)<\infty.
\end{equation}
\end{theorem}

\begin{proof}We apply Proposition~\ref{prop:subcritical-vertex-localization} with $B=\{x:q_\mu(x)\ls s/N\}$, for $0<s\ls1$.
Then we get the comparison
\begin{equation}\label{eq:vertex-depth-comparison}
e^{-1}Nw_\mu(s/N)\ls\mathbb{E}V_N(B)\ls Nw_\mu(s/N).
\end{equation}
By \eqref{eq:prelim-wet-doubling-bound} and \eqref{eq:prelim-wet-relative}, if $N > t_n^{-1}$
$$c_{n,\varepsilon} s^{1+\varepsilon}w_\mu(1/N)\ls w_\mu(s/N)\ls D_n s^{\alpha_n}w_\mu(1/N).$$
Dividing by $\mathbb{E}V_N\approx_n Nw_\mu(1/N)$ we get \eqref{eq:vertex-depth-near-zero}.

Next choose $s_n\in(0,1)$ so that \eqref{eq:prelim-wet-relative} gives $w_\mu(s_nt)\ls\tfrac12 w_\mu(t)$ for every $0<t<t_n$. Using again Proposition~\ref{prop:subcritical-vertex-localization} for $B=\{s_n/N<q_\mu\ls1/N\}$ we get
$$\mathbb{E}V_N(B)\gr e^{-1}N[w_\mu(1/N)-w_\mu(s_n/N)]\gr\frac{N}{2e}w_\mu(1/N).$$
The upper bound for $\mathbb{E}V_N$ in Corollary~\ref{cor:logconcave-summary} proves \eqref{eq:vertex-depth-annulus}.

For $B=\{x:q_\mu(x)>u/N\}$, the upper bound of \eqref{eq:localized-vertex-bounds} gives
\begin{align*}
\mathbb E V_N(B) &\ls2N\int_{\{q_\mu>u/N\}}e^{-\kappa_n(N-1)q_\mu(x)}\,d\mu(x)\\
 &\ls2N\exp\!\left(-\frac{\kappa_n(N-1)u}{2N}\right)\Phi_\mu\!\left(\frac{\kappa_n(N-1)}2\right).
\end{align*}
Lemma~\ref{lem:Phi-doubling} shows that the last factor is bounded from above by $C_nw_\mu(1/N)$. Since $N\gr2$, the exponential factor is at most $e^{-\kappa_nu/4}$. Dividing by $\mathbb EV_N$ and using its lower bound,
we obtain \eqref{eq:vertex-depth-large}.

Integrating the two tail estimates, and using the fact that $\int_0^1 s^{\alpha_n-r-1}\,ds<\infty$
when $r<\alpha_n$, we obtain the stated moment bounds. Log-concavity implies that $\mu(\{x:q_\mu(x)=0\})=0$. Applying Proposition~\ref{prop:subcritical-vertex-localization} with $B=\{x:q_\mu(x)=0\}$ we have $\Pi_{\mu,N}\{0\}=0$, and
hence the inverse powers are defined.
\end{proof}

Theorem~\ref{th:logconcave-sample-growth} compares $\mathbb{E}M_N$ and $\mathbb{E}f_0(P_N)$ for different values of $N$.

\begin{theorem}\label{th:logconcave-sample-growth}
Let $n\gr1$, $\varepsilon \in (0,1)$ and $\alpha_n=2/(n+1)$. There exist constants $N_n\gr 2$ and $C_n \gr c_{n,\varepsilon}>0$ such that for every log-concave probability measure $\mu$ on $\mathbb R^n$ and every integers $S\gr N\gr N_n$,
\begin{align}
c_{n,\varepsilon} (N/S)^{1+\varepsilon}\,\mathbb E M_N &\ls \mathbb E M_S\ls C_n(N/S)^{\alpha_n}\,\mathbb E M_N, \label{eq:cross-size-measure}\\
c_{n,\varepsilon} (S/N)^{-\varepsilon}\,\mathbb E V_N &\ls \mathbb E V_S \ls C_n(S/N)^{1-\alpha_n}\,\mathbb E V_N. \label{eq:cross-size-vertices}
\end{align}
The exponent $\alpha_n$ in the right hand bound of \eqref{eq:cross-size-measure} is optimal over log-concave probability measures.
\end{theorem}

\begin{proof}Equations~\eqref{eq:prelim-wet-doubling-bound} and \eqref{eq:prelim-wet-relative} give, for $s\ls t<t_n$ , $w_\mu(t)\ls A_\varepsilon^n(t/s)^{1+\varepsilon}w_\mu(s)$ and $w_\mu(s)\ls D_n(s/t)^{\alpha_n}w_\mu(t)$, respectively.
Substitute $s=1/S$ and $t=1/N$. By Corollary~\ref{cor:logconcave-summary}, $\mathbb E M_N\approx_n w_\mu(1/N)$ and
$\mathbb E V_N\approx_n Nw_\mu(1/N)$. These comparisons give both inequalities. For normalized volume
on a smooth convex body, $w_\mu(t)\approx t^{2/(n+1)}$ as $t\to 0^+$, which implies sharpness.
\end{proof}

\bigskip

\noindent {\bf Acknowledgements.} I would like to thank A.~Giannopoulos for helpful discussions.

\bigskip

\noindent\textbf{AI Usage Statement.} The author acknowledges the assistance of ChatGPT (OpenAI) at the final stage of the preparation of this work: this included proof checking, corrections and suggestions on the presentation.  The author takes full responsibility for the content and correctness of the manuscript.

\bigskip


\bigskip 

\medskip

\noindent\textbf{2020 Mathematics Subject Classification.}
Primary 60D05, 52A22; Secondary 52B11, 60E15.

\smallskip

\noindent\textbf{Keywords.} Random polytopes, wet-part doubling, Tukey half-space depth, log-concave probability measures,
missing measure, expected face numbers, vertex localization, moment inequalities.

\bigskip

\bigskip

\bigskip

\noindent \textsc{Minas \ Pafis}: Department of Mathematics, National and Kapodistrian University of Athens, Panepistimioupolis 157-84,
Athens, Greece.

\smallskip

\noindent \textit{E-mail:} \texttt{mipafis@math.uoa.gr}


\footnotesize
\begin{thebibliography}{99}

\bibitem{Barany-1989} I. B\'ar\'any, \textit{Intrinsic volumes and $f$-vectors of random polytopes},
Math. Ann. {285} (1989), 671--699.

\bibitem{Barany-1992} I. B\'ar\'any, \textit{Random polytopes in smooth convex bodies},
Mathematika {39} (1992), 81--92.

\bibitem{Barany-Buchta-1993} I. B\'ar\'any and C. Buchta,
\textit{Random polytopes in a convex polytope, independence of shape, and concentration of vertices},
Math. Ann. {297} (1993), 467--497.

\bibitem{Barany-Furedi-1988}
I. B\'ar\'any and Z. F\"uredi,
\textit{On the shape of the convex hull of random points},
Probab. Theory Related Fields {77} (1988), 231--240.

\bibitem{Barany-Larman-1988}
I. B\'ar\'any and D. G. Larman,
\textit{Convex bodies, economic cap coverings, random polytopes},
Mathematika {35} (1988), 274--291.

\bibitem{Barany-Et-Al-2020}
I. B\'ar\'any, M. Fradelizi, X. Goaoc, A. Hubard and G. Rote,
\textit{Random polytopes and the wet part for arbitrary probability distributions},
Ann. Henri Lebesgue {3} (2020), 701--715.

\bibitem{Brazitikos-Giannopoulos-Pafis-Depth-2024}
S. Brazitikos, A. Giannopoulos and M. Pafis,
\textit{Half-space depth of log-concave probability measures},
Probab. Theory Related Fields {188} (2024), 309--336.

\bibitem{Brazitikos-Giannopoulos-Pafis-Threshold-2024}
S. Brazitikos, A. Giannopoulos and M. Pafis,
\textit{Threshold for the expected measure of random polytopes},
Math. Ann. {388} (2024), 2991--3024.


\bibitem{Brunel-2020} V.-E. Brunel, \textit{Deviation inequalities for random polytopes in arbitrary convex bodies},
Bernoulli {26} (2020), 2488--2502.

\bibitem{Buchta-1984} C. Buchta, \textit{Stochastische Approximation konvexer Polygone},
Z. Wahrscheinlichkeitstheorie verw. Gebiete {67} (1984), 283--304.

\bibitem{Efron-1965} B. Efron, \textit{The convex hull of a random set of points},
Biometrika {52} (1965), 331--343.

\bibitem{Ewald-Larman-Rogers-1970} G. Ewald, D. G. Larman and C. A. Rogers,
\textit{The directions of the line segments and of the $r$-dimensional balls on the boundary of a convex body in Euclidean space},
Mathematika {17} (1970), 1--20.

\bibitem{Fradelizi-Langharst-Liu-MarinSola-Tang-2026} M.~Fradelizi, D.~Langharst, J.~Liu, F.~Mar\'in Sola and S.~Tang, \textit{Gr\"unbaum's inequality for Gaussian and convex probability measures},
J. Math. Pures Appl. {213} (2026), 103938.

\bibitem{Giannopoulos-Pafis-wet} A.~Giannopoulos and M.~Pafis, \textit{Wet-part doubling for log-concave probability measures}, \url{https://arxiv.org/abs/2611.29020}.

\bibitem{Hayakawa-Lyons-Oberhauser-2023} S. Hayakawa, T. Lyons and H. Oberhauser,
\textit{Estimating the probability that a given vector is in the convex hull of a random sample},
Probab. Theory Related Fields {185} (2023), 705--746.


\bibitem{Kabluchko-Thale-Zaporozhets-2020} Z. Kabluchko, C. Th\"ale and D. Zaporozhets,
\textit{Beta polytopes and Poisson polyhedra: $f$-vectors and angles}, Adv. Math. {374} (2020), Article 107333.

\bibitem{Macbeath-1952} A. M. Macbeath, \textit{A theorem on non-homogeneous lattices},
Ann. of Math. (2) {56} (1952), 269--293.

\bibitem{McMullen-1970} P. McMullen, \textit{The maximum numbers of faces of a convex polytope},
Mathematika {17} (1970), 179--184.


\bibitem{Pafis-caps} M.~Pafis, \textit{Economic cap coverings for log-concave measures},
\url{https://arxiv.org/abs/2611.29013}.

\bibitem{Reitzner-2005} M. Reitzner, \textit{The combinatorial structure of random polytopes},
Adv. Math. {191} (2005), 178--208.

\bibitem{Reitzner-Survey-2010} M. Reitzner, \textit{Random polytopes}, in {New Perspectives in Stochastic Geometry},
W. S. Kendall and I. Molchanov (eds.), Oxford University Press, 2010, pp.~45--76.

\bibitem{Renyi-Sulanke-1963} A. R\'enyi and R. Sulanke, \textit{\"Uber die konvexe H\"ulle von $n$ zuf\"allig gew\"ahlten Punkten},
Z. Wahrscheinlichkeitstheorie verw. Gebiete {2} (1963), 75--84.

\bibitem{Renyi-Sulanke-1964} A. R\'enyi and R. Sulanke, \textit{\"Uber die konvexe H\"ulle von $n$ zuf\"allig gew\"ahlten Punkten II},
Z. Wahrscheinlichkeitstheorie verw. Gebiete {3} (1964), 138--147.

\bibitem{Schutt-Werner-1990} C. Sch\"utt and E. M. Werner, \textit{The convex floating body}, Math. Scand. {66} (1990), 275--290.

\bibitem{Vu-2005} V. H. Vu, \textit{Sharp concentration of random polytopes}, Geom. Funct. Anal. {15} (2005), 1284--1318.

\bibitem{Ziegler-1995} G. M. Ziegler, \textit{Lectures on Polytopes},  Graduate Texts in Mathematics, 152. Springer-Verlag, New York, 1995. x+370 pp.

\end{thebibliography}
\end{document}